\documentclass{article}

\usepackage{iclr2026_conference,times}
\iclrfinalcopy

\usepackage{amsmath,amsfonts,bm}

\def\eqref#1{equation~\ref{#1}}

\def\1{\bm{1}}

\DeclareMathAlphabet{\mathsfit}{\encodingdefault}{\sfdefault}{m}{sl}
\SetMathAlphabet{\mathsfit}{bold}{\encodingdefault}{\sfdefault}{bx}{n}

\newcommand{\E}{\mathbb{E}}

\newcommand{\R}{\mathbb{R}}

\newcommand{\Cov}{\mathrm{Cov}}

\DeclareMathOperator*{\argmin}{arg\,min}

\usepackage{hyperref}
\usepackage{url}
\usepackage{ifthen}
\newboolean{commentsOn}
\setboolean{commentsOn}{true}

\ifthenelse{\boolean{commentsOn}}
{\newcommand{\hongli}[1]{{\color{red}{\bf HL:} #1}}}
{\newcommand{\hongli}[1]{}}

\usepackage{amsthm}
\usepackage{booktabs}
\usepackage{multirow}
\usepackage{array}
\usepackage{algorithm}
\usepackage{algorithmic}
\usepackage{enumitem}
\usepackage[most]{tcolorbox}
\usepackage{microtype}

\definecolor{Navy}{RGB}{0,0,128}

\newcommand{\cP}{\mathcal{P}}

\newcommand{\cR}{\mathcal{R}}

\renewcommand{\Pr}{\mathbb{P}}
\newcommand{\norm}[1]{\left\lVert #1 \right\rVert}
\newcommand{\dnorm}[1]{\left\lVert #1 \right\rVert_{*}}
\newcommand{\one}{\mathbf{1}}

\newcommand{\T}{\top}

\newcommand{\CE}{\textup{\textsc{ce}}}
\newcommand{\ED}{\textup{\textsc{ed}}}
\newcommand{\HD}{\textup{\textsc{hd}}}
\newcommand{\BuildPool}{\textsc{BuildPool}}

\theoremstyle{plain}
\newtheorem{theorem}{Theorem}
\newtheorem{proposition}{Proposition}
\newtheorem{lemma}{Lemma}

\theoremstyle{definition}

\theoremstyle{remark}

\makeatletter
\newcommand{\appendixnumbering}{%
  \setcounter{theorem}{0}%
  \setcounter{proposition}{0}%
  \setcounter{lemma}{0}%
  \setcounter{corollary}{0}%
  \setcounter{definition}{0}%
  \setcounter{assumption}{0}%
  \setcounter{remark}{0}%
  \@addtoreset{theorem}{section}%
  \renewcommand{\thetheorem}{\thesection.\arabic{theorem}}%
  \let\c@proposition\c@theorem
  \let\c@lemma\c@theorem
  \let\c@corollary\c@theorem
  \let\c@definition\c@theorem
  \let\c@assumption\c@theorem
  \let\c@remark\c@theorem
  \renewcommand{\theproposition}{\thetheorem}%
  \renewcommand{\thelemma}{\thetheorem}%
  \renewcommand{\thecorollary}{\thetheorem}%
  \renewcommand{\thedefinition}{\thetheorem}%
  \renewcommand{\theassumption}{\thetheorem}%
  \renewcommand{\theremark}{\thetheorem}%
}
\makeatother

\newtcolorbox{claimbox}[1][]{%
  enhanced, breakable, colback=black!3, colframe=black!40,
  boxrule=0.4pt, arc=1pt, left=4pt, right=4pt, top=3pt, bottom=3pt,
  fonttitle=\bfseries\small, title={#1}}

\renewcommand{\eqref}[1]{\textup{(\ref{#1})}}

\title{\textbf{Unsupervised Learning of Self-Consistent Dual Prices for Column Generation}}

\author{
Xinyuan Zhang$^{1}$ \quad
Hongli Li$^{2}$ \quad
Yu Yang$^{3}$ \quad
Satish Ukkusuri$^{2}$ \quad
Xinwu Qian$^{1}$\thanks{Corresponding author.}\\[0.5em]
$^{1}$Department of Civil and Environmental Engineering, Rice University\\
$^{2}$Lyles School of Civil Engineering, Purdue University\\
$^{3}$Department of Industrial and Systems Engineering, University of Florida\\
\phantom{$^{3}$}Center for Applied Optimization, University of Florida\\[0.5em]
\texttt{\{xz125,xinwu.qian\}@rice.edu}\\
\texttt{\{li5125,sukkusur\}@purdue.edu}\\
\texttt{yu.yang@ise.ufl.edu}
}

\begin{document}

\maketitle

\begin{abstract}
Column generation (CG) underpins algorithms for large-scale integer programming by generating columns without explicitly enumerating the full column pool. A fundamental challenge for CG is primal degeneracy in the restricted master problem (RMP), which can lead to repeated costly pricing  subproblems that change dual prices without improving primal objective. To address this issue, we propose an unsupervised learning framework that trains a neural network to predict self-consistent dual prices (SCDP), whose displacement from the current RMP dual agrees with the ascent step over the dual objective induced by their own pricing responses. We prove that, at exact self-consistency, following SCDP guarantees sufficient ascent on the smoothed full-dual bound, thereby closing primal-dual gap even when the RMP objective stalls. We derive a proximal loss function from the smoothed full-dual objective and obtain its gradient directly from perturbed pricing responses, enabling gradient-based training. To make training practical, we establish that an unbiased gradient estimate can be obtained with a single perturbed pricing solve per training iteration. At deployment, the trained network predicts dual prices to guide column discovery, while exact pricing at the RMP dual preserves LP optimality. Experiments demonstrate runtime reductions of 63\%, 94\%, and 47\% on the capacitated vehicle routing problem, its variant with time windows, and the cutting stock problem, respectively.

\end{abstract}

\section{Introduction}
\label{sec:intro}

Column generation (CG) solves linear programs whose columns are far too numerous to enumerate, and it is the core of branch-and-price algorithms for routing, scheduling, and cutting stock \citep{dantzig1960decomposition,gilmore1961linear,barnhart1998branch,desrosiers2005primer}. Each iteration of CG solves a restricted master problem (RMP) over the columns generated so far, receives its optimal dual, and calls a pricing subproblem (PP) that searches the full column pool for a column of negative reduced cost. One central bottleneck in CG is its slow convergence caused by degeneracy in RMPs, often associated with highly overlapping columns. When the RMP is degenerate, a new column may violate the dual constraint at the current optimal dual solution while leaving another solution on the RMP’s optimal dual face feasible. Adding that column then leaves the RMP objective unchanged. Thus, pricing at an optimal RMP dual solution can produce columns that exclude only the current solution, leading to slow progress \citep{luebbecke2005selected,elhallaoui2005dynamic}, as illustrated by standard CG in Figure~\ref{fig:dual_face} (gray line). Rather than relying on RMP to revise the dual solution after each round of columns, we ask:

\begin{figure}[htb]
    \centering
    \includegraphics[width=0.8\linewidth]{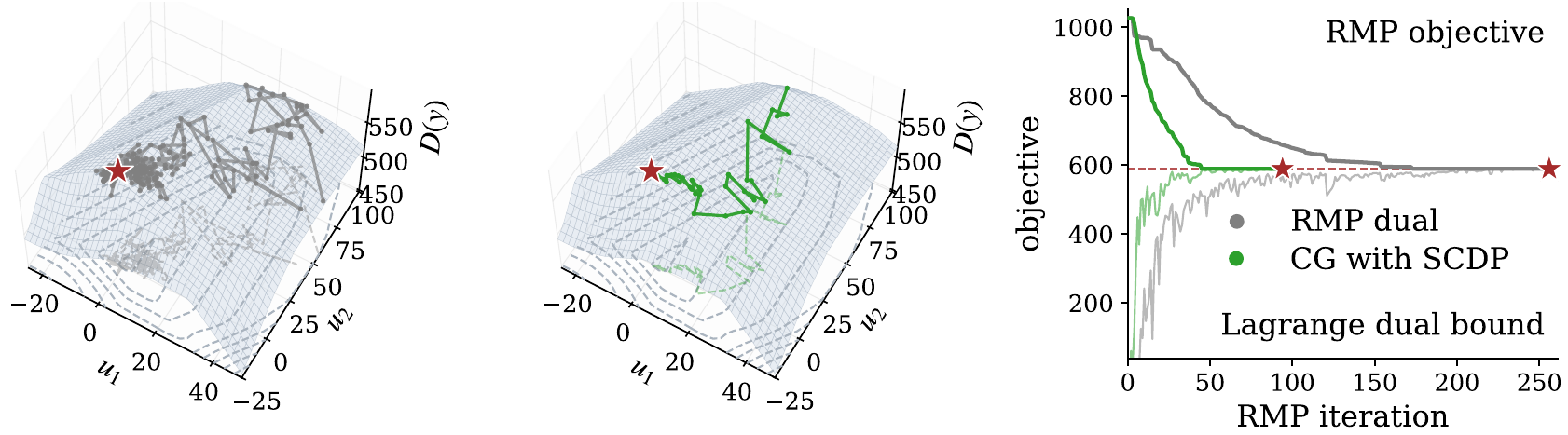}
    \caption{Illustration of SCDP-guided CG (middle) reaching LP optimality in 92 iterations on a CVRPTW instance (Solomon R201), versus 256 iterations for standard CG (left). The right panel shows the corresponding progress in RMP objectives and Lagrangian dual bound. }
    \label{fig:dual_face}
\end{figure}

\begin{quote}\itshape
Can we predict dual prices that guarantee progress toward solving the full master problem, without first generating the columns they induce?
\end{quote}

This question, however, involves a reciprocal dependence that is intrinsically difficult to resolve. Guaranteeing CG progress requires the predicted dual to account for the full column pool's response. Yet this response depends on the dual variables themselves, because changing the dual also changes which columns are generated and, consequently, the progress they support. One may address this issue in three ways (see Sec.~\ref{sec:related} for a broader discussion). First, a new dual can be obtained by using previously generated columns, as in stabilization around a reference point~\citep{pessoa2018automation}. But this is blind to how full column pool responds to the new dual. Alternatively, one may also predict future information, with the optimal dual of the full master as the natural target~\citep{kraul2023machine}. But this requires instance-specific labels that may not generalize, and more importantly, knowing optimal dual does not translate into dual solutions useful to the current CG state. The third way is to directly tackle the dependence itself, by adjusting the dual using the columns it induces until the proposed move agrees with its own pricing response.  Unfortunately, this is as difficult as solving the CG problem itself~\citep{benamor2009choice}, and the gains are quickly outweighed by the excessive computational effort.

\noindent\textbf{Contribution.} We address the above reciprocal dependence by deriving a sufficient condition for dual-bound improvement that turns the search for improving dual solutions into an unsupervised learning problem. Once trained, the model predicts improving dual solutions from the current CG state without first generating the columns they induce. Figure~\ref{fig:dual_face} provides an example of the resulting acceleration (green line). Our contributions are as follows.
\begin{itemize}[leftmargin=*,itemsep=1pt,topsep=2pt]
\item We establish a connection between a dual's induced response and the progress it supports. Specifically, we define a \emph{self-consistent dual price} (SCDP) whose displacement from the current RMP dual agrees with the ascent step induced by its own mean perturbed pricing response. We prove that exact self-consistency yields sufficient ascent on the smoothed full-dual bound, therefore guarantees to close primal-dual gap even when the RMP objective stalls. 

\item This self-consistency condition subsequently allows one to learn the dual without first computing them. We derive a strongly convex loss function whose unique minimizer is the SCDP and whose gradient measures the violation of self-consistency. Consequently, the pricing response at a predicted dual supplies the training signal needed to improve that prediction, without reference dual labels or differentiation through the combinatorial pricing solver. 

\item We make this learning objective practical by establishing when solutions of a single PP can be used to obtain unbiased gradient estimate without solving multiple PPs. Specifically, we prove a computable condition under which re-pricing the resulting column pool recovers exact full-pool responses across perturbations. For uncertified pools, we derive a correction that removes gradient bias using only one extra exact perturbed solve.
\end{itemize}

\section{Learning Self-consistent Dual Prices for Column Generation}
\label{sec:objective}


\noindent\textbf{Preliminary.}
CG solves linear programs of the form
\[
P=\min_{w\ge0}\Big\{\sum_{x\in\cR}c_xw_x:\ \sum_{x\in\cR}a_xw_x=b\Big\}
\tag{MP}\label{eq:raw-master}
\]
without enumerating a column pool $\cR$. Each column $x\in\cR$ is a feasible
structure of a combinatorial subproblem, such as a route or a cutting pattern, with cost
$c_x$ and coupling coefficients $a_x\in\R^m$. The pool is finite but typically
exponential in size, and we assume that the master problem \eqref{eq:raw-master} is feasible with finite
optimal value. At iteration $t$, CG solves the restricted master problem (RMP) over a
subset $\cR_t\subseteq\cR$, obtains its optimal dual $y_t$, and solves the pricing
subproblem
\[
\min_{x\in\cR}\ \bar c_x(y_t),\qquad \bar c_x(q)=c_x-q^\T a_x .
\tag{PP}\label{eq:pp}
\]
Columns of negative reduced cost are added to $\cR_{t+1}$, and CG terminates when exact
pricing returns none, in which case the RMP solution is optimal for
\eqref{eq:raw-master}.

\begin{figure}[htb]
    \begin{center}
        \includegraphics[width=\linewidth]{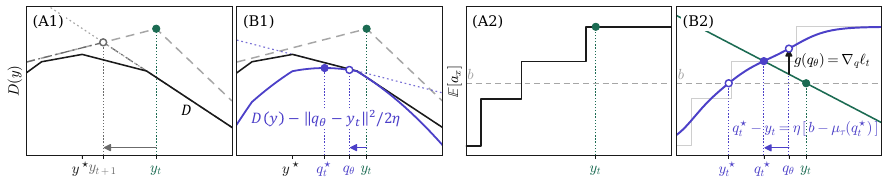}
    \end{center}
    \caption{Illustration of our core idea. (A1)~CG maximizes the RMP dual, which overestimates the full dual $D$. (A2)~The response $Ua_{x_q}$ is piecewise constant in $q$, so the subgradient $b-Ua_{x_q}$ jumps. (B1)~Penalizing the move from $y_t$ makes the maximizer unique, and a learned SCDP $q_\theta$ approximates it. (B2)~The smoothed response $u_\tau$ is continuous, and $q_t^\star$ is where it meets $b-(q-y_t)/\eta$.}
    \label{fig:core-idea}
\end{figure}

\noindent\textbf{CG from the dual side.}
In the dual problem, every column corresponds to a constraint $a_x^\T q\le c_x$ on the dual vector $q\in\R^m$, and each PP acts as a separation oracle for the full dual polyhedron.
The dual feasible region of the RMP contains only the generated column constraints, so it is an outer approximation of the full dual polyhedron, and $y_t$ is one of its optimal solutions. A negative-reduced-cost column cuts off $y_t$ (Figure~\ref{fig:core-idea}, A1), but need not eliminate the entire optimal face. If the added cuts leave any point on that face feasible, reoptimizing the RMP returns another dual solution without changing the objective. While the RMP objective is determined by the generated columns, pricing searches the full column pool at $y_t$. Its response therefore provides first-order information about the Lagrangian dual function. We therefore seek to use this information to raise the lower bound, narrowing the primal--dual gap. This raises a direct question: \emph{can we use pricing responses to construct dual solutions that improve the Lagrange dual bound, even when the RMP objective stalls?}

\noindent\textbf{From cuts to learned dual bound ascent.}
We seek a sufficient condition under which a proposed dual
price, together with its own pricing response, certifies
ascent of a Lagrangian dual bound. Developing this condition
and a differentiable objective for learning such dual prices
requires addressing three obstacles, which the following
subsections tackle in turn.
\begin{enumerate}[label={\textit{Obstacle~(\roman*)}}, wide=0pt]
\item The Lagrangian dual function of \eqref{eq:raw-master}
equals $-\infty$ at any price for which some column has
negative reduced cost. To make ascent possible, we need
to bound the total column weight.
\item The dual bound is generally nonsmooth because the changes in column selected by pricing subproblems can abruptly change its slope. To obtain a differentiable learning objective, we need to smooth the dual bound.
\item Even after smoothing, an explicit gradient step
need not improve the dual bound because the pricing
response changes as the price moves. We therefore require
the displacement from $y_t$ to agree with the gradient
induced by the response at the resulting price. 
\end{enumerate}


\subsection{The Lagrangian dual function of the normalized master problem}
\label{sec:master}

To address obstacle~(i), we construct a Lagrangian dual
function that remains finite even when some columns have
negative reduced cost. Choose $U>0$ so that adding $\sum_{x\in\cR}w_x\le U$ preserves the optimal value $P$ and the feasibility of every RMP. An empty column $0$ with $c_0=0$ and $a_0=0$ absorbs the unused weight, and with $\cR_0=\cR\cup\{0\}$, the normalized master problem (NMP) is
\begin{equation}
    \label{eq:master}
    P=\min_{w\ge0}\Big\{\sum_{x\in\cR_0}c_xw_x:\ \sum_{x\in\cR_0}a_xw_x=b,\ \ \sum_{x\in\cR_0}w_x=U\Big\}. \tag{NMP}
\end{equation}

We now relax the coupling constraints $\sum_xa_xw_x=b$ using dual prices $q$, while retaining nonnegativity and the weight constraint $\sum_xw_x=U$. The remaining feasible set is a compact scaled simplex, so its linear objective has a finite minimum for every $q$, including prices with negative reduced costs. The resulting Lagrangian dual function is (with its full derivations in Appendix \ref{app:lagrange_dual_function})

\begin{equation}
    \label{eq:full-dual}
    D(q)=b^\T q+U\min_{x\in\cR_0}\big(c_x-q^\T a_x\big).
\end{equation}

As the minimum of finitely many affine functions, $D$ is finite, concave, and piecewise affine. It satisfies $D(q)\le P$ for every $q$, and LP strong duality gives $\max_qD(q)=P$ (Appendix~\ref{app:normalization}). Pricing also provides first-order information: if $x_q$ attains the minimum in Eq.\eqref{eq:full-dual}, then $b-Ua_{x_q}$ is a subgradient of $D$ at $q$. However, this vector stays constant while the same column minimizes reduced cost and can jump when the minimizing column changes (Figure~\ref{fig:core-idea}, A2), motivating the smoothing in the next subsection.


\subsection{Dual gradients from perturbed pricing}
\label{sec:ascent}
To tackle obstacle~(ii), we smooth $D$ by averaging
the optimal pricing value under random cost
perturbations, following \citet{berthet2020learning}.
Applying independent perturbations to individual
columns would require a separate cost for each of
exponentially many columns, which is impractical. We hence perturb the primitive costs used in \eqref{eq:pp}, such as arc costs
in routing, without changing column feasibility. Because columns share primitives,
their perturbed scores are generally dependent. Here we establish conditions under which these perturbations yield a differentiable dual bound whose gradient can be estimated without bias from exact perturbed pricing responses.

Formally, let $z_x\in\R^d$ be the primitive representation of column $x$, for instance the arcs a route uses or the number of pieces of each item in a cutting pattern, with $z_0=0$. For a random vector $\epsilon\in\R^d$ and a temperature $\tau>0$, the perturbed solver return and the smoothed full dual ar
\begin{equation}
    \label{eq:perturbed}
    x(q,\epsilon)\in\argmin_{x\in\cR_0}
    \big\{\bar c_x(q)-\tau z_x^\T\epsilon\big\},
    \quad
    D_\tau(q)=b^\T q+U\,\E_\epsilon
    \Big[\min_{x\in\cR_0}
    \big\{\bar c_x(q)-\tau z_x^\T\epsilon\big\}\Big].
\end{equation}
Computing $x(q,\epsilon)$ changes only the arc costs without modifying the solver. The perturbations alter the scores of columns but never their feasibility, and columns that share arcs receive correlated shifts.

\begin{proposition}[Gradient from perturbed dual]
    \label{prop:oracle-gradient}
    Assume that $\epsilon$ has zero mean, a density, and a finite first moment, and that vectors $z_x$, $x\in\cR_0$, are pairwise distinct, so that no column shares the representation $z_0=0$ of the empty column, and that every perturbed pricing problem is solved exactly over $\cR_0$. Then, for every $q$, the perturbed winner $x(q,\epsilon)$ is almost surely unique, $D_\tau$ is concave and differentiable, and
    \begin{equation}
        \label{eq:oracle-gradient}
        \nabla D_\tau(q)=b-u_\tau(q),
        \qquad
        u_\tau(q)=U\,\E_\epsilon\big[a_{x(q,\epsilon)}\big].
    \end{equation}
\end{proposition}

The proof is given in Appendix~\ref{app:gradient}.
{Concavity holds for every CG master without problem-specific verification: for each $\epsilon$, every score $\bar c_x(q)-\tau z_x^\T\epsilon$ is affine in $q$, so its minimum over $\cR_0$ and its expectation are concave.}
We call $u_\tau(q)$ the \emph{mean coupling response},
the expected row activity obtained when the perturbed
pricing winner carries weight $U$.
The gradient $b-u_\tau(q)$ measures the mismatch
between the required and expected row activity,
and varies continuously with $q$
(Figure~\ref{fig:core-idea}, B2).
Each exact perturbed pricing response therefore supplies
an unbiased gradient estimate $b-Ua_{x(q,\epsilon)}$.
Smoothing preserves the lower bound
$D_\tau(q)\le D(q)\le P$, with
$D(q)-D_\tau(q)=O(\tau)$
(Appendix~\ref{app:smoothing}).

\subsection{Learning self-consistent dual prices}
\label{sec:scdp}

To address obstacle~(iii), at any given RMP iteration $t$, we seek a self-consistent dual price (SCDP) $q_t^\star$
whose own pricing response accounts for the move from $y_t$. This self-consistency requires
\begin{equation}
    \label{eq:consistency}
    q_t^\star-y_t
    =\eta\big[b-u_\tau(q_t^\star)\big]
    =\eta\,\nabla D_\tau(q_t^\star),
\end{equation}
where $\eta>0$ is a step size.
Since $q_t^\star$ appears on both sides,
\eqref{eq:consistency} is a fixed-point condition.
Rearranging it gives
$(q_t^\star-y_t)/\eta-\nabla D_\tau(q_t^\star)=0$,
which is precisely the stationarity condition of the loss
\begin{equation}
    \label{eq:anchored-loss}
    \ell_t(q)=-D_\tau(q)+\frac{1}{2\eta}\norm{q-y_t}^2,
    \qquad
    \nabla\ell_t(q)=\frac{1}{\eta}
    \Big[(q-y_t)-\eta\big(b-u_\tau(q)\big)\Big].
\end{equation}

{Because $D_\tau$ is concave, $\ell_t$ is $(1/\eta)$-strongly convex, so its minimizer is the unique solution of \eqref{eq:consistency}.} The SCDP is therefore the proximal point of $-D_\tau$ at $y_t$. Its closest methodological antecedent is proximal stabilization in CG \citep{benamor2009choice}, which regularizes a restricted-master model built from previously generated columns. In contrast, the SCDP proximal objective is defined by the smoothed full Lagrangian dual over the entire column family. By \eqref{eq:consistency}, the displacement from $y_t$ is determined by the full-pool pricing response induced at the minimizer itself. Crucially, optimizing this full-pool objective does not require enumerating its columns, because perturbed pricing provides unbiased stochastic estimates of its gradient directly from the full column family. This turns dual prediction from matching a precomputed reference dual into learning an implicit, state-dependent target directly from pricing feedback.

This structure is reflected directly in the gradient of \eqref{eq:anchored-loss}, which compares the proposed move $q-y_t$ with the move $\eta(b-u_\tau(q))$ induced by the pricing response at $q$. It is precisely the self-consistency residual scaled by $1/\eta$. The residual vanishes at $q_t^\star$, and its norm controls the distance to this target (Appendix~\ref{app:scdp-inexact}). Concavity of $D_\tau$ further yields the following sufficient-ascent guarantee.

\begin{theorem}[Sufficient ascent of SCDP]
    \label{thm:scdp-ascent}
    {Under the assumptions of Proposition~\ref{prop:oracle-gradient}, so that} $D_\tau$ is concave and differentiable,
    let $\eta>0$. For any RMP price $y_t$, the
    self-consistency condition~\eqref{eq:consistency}
    has a unique solution $q_t^\star$ satisfying
    \begin{equation}
        D_\tau(q_t^\star)-D_\tau(y_t)
        \geq
        \frac{\|q_t^\star-y_t\|^2}{\eta}.
        \label{eq:scdp-sufficient-ascent}
    \end{equation}
    Consequently, the SCDP strictly improves $D_\tau$ unless $y_t$ already maximizes
    $D_\tau$, in which case $q_t^\star=y_t$.
\end{theorem}

The proof is given in Appendix~\ref{app:scdp}.
For any nonzero exact SCDP step, the lower bound in \eqref{eq:scdp-sufficient-ascent} is strictly positive,
so the theorem guarantees dual-bound improvement.
With $D_\tau$ the lower bound on MP and the current RMP objective the primal
upper bound, this improvement narrows the
primal--dual gap at the current CG iteration,
even when the RMP stalls.

\paragraph{Unsupervised learning from pricing feedback.}
\label{sec:training}
The loss in \eqref{eq:anchored-loss} provides a direct
objective for learning the SCDP. Consequently, we train a network
parameterized by $\theta$ to predict SCDP
$q_\theta(s_t)$ from the CG state $s_t$, comprising
the instance, $\cR_t$, and $y_t$. Using recorded CG
states, we minimize
\begin{equation}
    \label{eq:training-objective}
    \min_\theta\ \E_{s_t}
    \big[\ell_t\big(q_\theta(s_t)\big)\big].
\end{equation}
Following Proposition~\ref{prop:oracle-gradient}, perturbed pricing at the
predicted price supplies an unbiased estimate of the
loss gradient. {Concretely, the unmodified pricing solver is called at $q=q_\theta(s_t)$ with randomly perturbed primitive costs, and the returned columns give the estimate \eqref{eq:mc-gradient} of $\nabla\ell_t(q)$, which is backpropagated through $q_\theta$ (Algorithm~\ref{alg:train}).} The network can therefore be trained
from pricing feedback without computing $q_t^\star$
as a label or differentiating through the pricing solver.
Learning this dependence offline therefore breaks the reciprocal
dependence issue when deployed during CG iterations, allowing the network to predict an approximate SCDP before generating the columns it
induces. Section~\ref{sec:replay} next develops efficient estimators
of this training gradient.
\section{Scalable Training with Unbiased Gradients}
\label{sec:replay}

While perturbed pricing enables gradient-based training, a single PP response can yield a noisy gradient estimate. The variance can be effectively reduced by averaging over $J$ independent responses, but direct computation requires $J$ exact pricing solves per training state. Since pricing is NP-hard in many CG applications, these repeated PP solves can make training prohibitively expensive. We address this issue by exploiting the ability of a pricing search to return multiple feasible columns: we retain these columns in a pool and re-evaluate their costs under each perturbation. A single pool-building PP solve can then supply all $J$ samples when the pool satisfies the certificate in Theorem~\ref{thm:ce-replay}, preserving unbiasedness while reducing variance. When the pool cannot be certified, only one additional exact perturbed pricing solve is needed to restore unbiasedness (Proposition~\ref{prop:unbiased-pool-correction}). This replaces $J$ separate pricing solves with one pool-building search and at most one additional solve, making SCDP applicable for broader CG applications with expensive pricing oracles.


\noindent\textbf{Certified column pools for unbiased gradient estimates.}
Write $\bar c_x(q)=c_x-q^\T a_x$ for the reduced cost of column
$x$ at $q$. The perturbed winner $x(q,\epsilon)$ in
\eqref{eq:perturbed} then minimizes
$\bar c_x(q)-\tau z_x^\T\epsilon$ over $\cR_0$.
With independent perturbations $\epsilon_1,\dots,\epsilon_J$,
Proposition~\ref{prop:oracle-gradient} gives the sample-average
estimate
\begin{equation}
    \label{eq:mc-gradient}
    \hat g=\frac{q-y_t}{\eta}-b
    +\frac{U}{J}\sum_{j=1}^{J}a_{x(q,\epsilon_j)},
    \qquad
    \E[\hat g]=\nabla\ell_t(q),
    \qquad
    \mathrm{Cov}(\hat g)
    =\tfrac{1}{J}\,\mathrm{Cov}\big(Ua_{x(q,\epsilon)}\big).
\end{equation}

We introduce the \emph{certified replay technique}: one search
can serve all $J$ perturbations. Specifically, a
certified enumeration (\CE) lists columns in
nondecreasing order of reduced cost at $q$, up to a depth
limit $L$. It returns a pool $\cP\subseteq\cR_0$ containing
$x_q$, a column of minimum reduced cost at $q$, together
with a lower bound $\Delta\ge0$ on how much worse every
omitted column is:
\begin{equation}
    \label{eq:pool}
    \bar c_x(q)\ge\bar c_{x_q}(q)+\Delta
    \quad\text{for every }x\in\cR_0\setminus\cP,
    \qquad
    \hat x(q,\epsilon)\in\argmin_{x\in\cP}
    \big\{\bar c_x(q)-\tau z_x^\T\epsilon\big\}.
\end{equation}
The pool is fixed before drawing the perturbations.
For each new perturbation, we re-price only the pooled
columns and take the \emph{pool winner} $\hat x(q,\epsilon)$
instead of solving \eqref{eq:pp} again. We call this step
a \emph{replay}. Replacing $x(q,\epsilon_j)$ by
$\hat x(q,\epsilon_j)$ in \eqref{eq:mc-gradient} gives
the replay estimator $\hat g_\cP$.

To certify exact replay, we must rule out any omitted column
becoming the perturbed winner. By \eqref{eq:pool}, every
omitted column starts at least $\Delta$ behind $x_q$,
and a perturbation can reduce this gap by at most
$\tau\norm{z_x-z_{x_q}}_1\norm{\epsilon}_\infty$.
If $\Delta$ exceeds this quantity for every omitted column,
each remains worse than $x_q\in\cP$, so the perturbed winner
must lie in the pool. This observation gives the following
sufficient condition for exact replay and the proof is supplied in Appendix~\ref{app:ce}. 

\begin{theorem}[Exact pool replay]
    \label{thm:ce-replay}
    Under the assumptions of
    Proposition~\ref{prop:oracle-gradient}, suppose that
    $\norm{\epsilon}_\infty\le1$ almost surely.
    Let $\cP$ and $\Delta$ be as in \eqref{eq:pool},
    and let $R\ge0$ be a known bound satisfying
    $\norm{z_x-z_{x_q}}_1\le R$ for every
    $x\in\cR_0\setminus\cP$.
    If $\Delta>\tau R$, then
    $\hat x(q,\epsilon)=x(q,\epsilon)$ almost surely.
\end{theorem}

For bounded perturbations, the normalization
$\norm{\epsilon}_\infty\le1$ can be imposed by absorbing
their scale into $\tau$, and a uniform noise on $[-1,1]^d$
satisfies it directly.

\noindent\textbf{Unbiased correction for uncertified column pools.}
On large instances, \CE\ may be too expensive. In vehicle
routing, for example, \eqref{eq:pp} is accelerated by imposing \emph{exact dominance} (\ED) or \emph{heuristic dominance} (\HD) rules. \ED\ retains optimal
solution of PP at $q$ but does not guarantee a global top-$L$
list, and \HD\ may eliminate the optimal solution.
Neither guarantees that the pool contains the perturbed
winner $x(q,\epsilon)$, so replay may be biased.
Fortunately, we can still correct this bias with only one additional exact perturbed pricing solve per training state. More generally, this correction applies to any nonempty pool $\cP\subseteq\cR_0$ fixed before drawing the $J$ independent
perturbations. 

Write $C_j=a_{\hat x(q,\epsilon_j)}$ and
$F_j=a_{x(q,\epsilon_j)}$. Choose $I$ uniformly from
$\{1,\ldots,J\}$, independently of the perturbations,
solve the perturbed pricing problem exactly at $(q,\epsilon_I)$,
and update the gradient:
\begin{equation}
    \widehat g_{\mathrm{corr}}
    =
    \frac{q-y_t}{\eta}-b
    +
    U\left(
        \frac{1}{J}\sum_{j=1}^J C_j
        +F_I-C_I
    \right).
    \label{eq:corrected-replay-gradient}
\end{equation}

\begin{proposition}[Unbiased correction of pool replay]
    \label{prop:unbiased-pool-correction}
    Under the assumptions of
    Proposition~\ref{prop:oracle-gradient} and the uniform
    sampling procedure above, the corrected estimator
    $\widehat g_{\mathrm{corr}}$ is unbiased.
\end{proposition}

The proof can be found in Appendix~\ref{app:correction},
and the detailed training and deployment procedures for learning SCDP with pool replay are
given in Algorithm~\ref{alg:train} in Appendix~\ref{app:E}.

\section{Experiments}
\label{sec:experiments}

We evaluate the learned SCDP on three classical applications of CG: the capacitated vehicle routing problem (CVRP), the CVRP with time window constraints (CVRPTW), and the one-dimensional cutting stock (CSP). These problems test SCDP across different pricing structures, with resource-constrained route search in CVRP and CVRPTW and bounded knapsack in CSP. {To test SCDP generality acrocs problem types, we evaluate on graph coloring (GCP) and generalized assignment (GAP), with maximum weight independent set and 0-1 knapsack pricing, respectively (Appendix~\ref{app:E_gen}).}

\noindent\textbf{Baseline.} We compare \texttt{SCDP} with standard CG, four dual-stabilization methods, and two learning-based methods. The stabilization baselines are minimum-norm dual stabilization (\texttt{QP}), which prices at the minimum-norm point of the optimal dual face of the RMP, interior point stabilization (\texttt{IPS}) \citep{rousseau2007interior}, automated LP-based stabilization (\texttt{ACLPS}) \citep{pessoa2018automation}, and primal-dual column generation (\texttt{PDCGM}) \citep{gondzio2016large}. The learning-based baselines \texttt{SPARSE} \citep{kraul2023machine} and \texttt{ASCG} \citep{shen2024adaptive} {predict an optimal dual of the full master and stabilize CG around the prediction, so we refer to them as oracle-dual predictors.} We train all learned methods on the same instances until their loss stabilizes, using the implementations, architectures, and hyperparameters specified in Appendix~\ref{app:E}.

\noindent\textbf{Instances.} We employ CVRP training states on 35-customer instances generated following \citet{queiroga2021optimal} and test on the 20 X-benchmark instances with 100--200 customers \citep{uchoa2017new}. For CVRPTW, we add time windows to the training generator and test on 116 instances, namely the 56 Solomon instances \citep{solomon1987algorithms} and 60 instances from the 200-customer Gehring--Homberger set \citep{homberger1999two} restricted to their first 100 customers. For CSP, we train on CUTGEN1 instances \citep{gau1995cutgen} and test on 45 BPPLIB instances from the AI/ANI, SSTriples, and GI families \citep{delorme2018bpplib}, which account for over 95\% of the runtime of standard CG on the library. Since no test instance is used in training and the routing models trained at $n=35$ are deployed without retraining, all results measure out-of-distribution performance.

\noindent\textbf{Solvers for pricing subproblems.} We solve routing PPs with RouteOpt \citep{routeopt} using exact-dominance labeling (\ED) and CSP PPs as bounded knapsack problems with Gurobi~12.0.2~\citep{gurobi}. Unless stated otherwise, each pricing call adds at most $K=1000$ columns for routing and $K=50$ for CSP, and all methods share the same pricer and column cap in every comparison. {Every run terminates only when exact pricing at the RMP dual certifies LP optimality, so all methods reach the same root-node LP optimum and differ only in the iterations and time they need.}

\subsection{Main results}
\label{sec:exp-transfer}

\begin{table}[htb]
    \centering
    \small
    \caption{CG performance. Competitor denotes the fastest non-SCDP baseline by total time: \texttt{SPARSE} for CVRP and CVRPTW, and \texttt{PDCGM} for CSP. The complete results can be found in the Appendix~\ref{app:E_add}.}
    \label{tab:main-results-summary}
    \setlength{\tabcolsep}{2pt}
    \begin{tabular}{@{}lrrrcccc@{}}
        \toprule
        & \multicolumn{3}{c}{Per-instance runtime (s): mean (std)}
        & \multicolumn{4}{c}{Total reduction (competitor / \texttt{SCDP})} \\
        \cmidrule(lr){2-4} \cmidrule(l){5-8}
        Benchmark ($K$) & Standard CG & Competitor & \texttt{SCDP} & CG time & RMP & PP & RMP iter. \\
        \midrule
        CVRP ($1000$) & 97.4 (217.3) & 51.6 (116.9) & \textbf{35.8} (81.4)
             & 48\% / \textbf{63\%} & 65\% / \textbf{85\%} & 28\% / \textbf{42\%} & 49\% / \textbf{69\%} \\

        CVRPTW ($1000$) & 124.6 (512.8) & 8.1 (12.8) & \textbf{7.8} (12.6)
               & \textbf{94\%} / \textbf{94\%} & \textbf{98\%} / \textbf{98\%} & 76\% / \textbf{78\%} & 69\% / \textbf{73\%} \\

        CSP ($50$) & 4.0 (4.0) & 3.2 (3.2) & \textbf{2.1} (2.6)
            & 18\% / \textbf{47\%} & 28\% / \textbf{52\%} & 16\% / \textbf{31\%} & 22\% / \textbf{49\%} \\
        \bottomrule
    \end{tabular}
\end{table}

\begin{figure}[htb]
    \centering
    \includegraphics[width=0.9\linewidth]{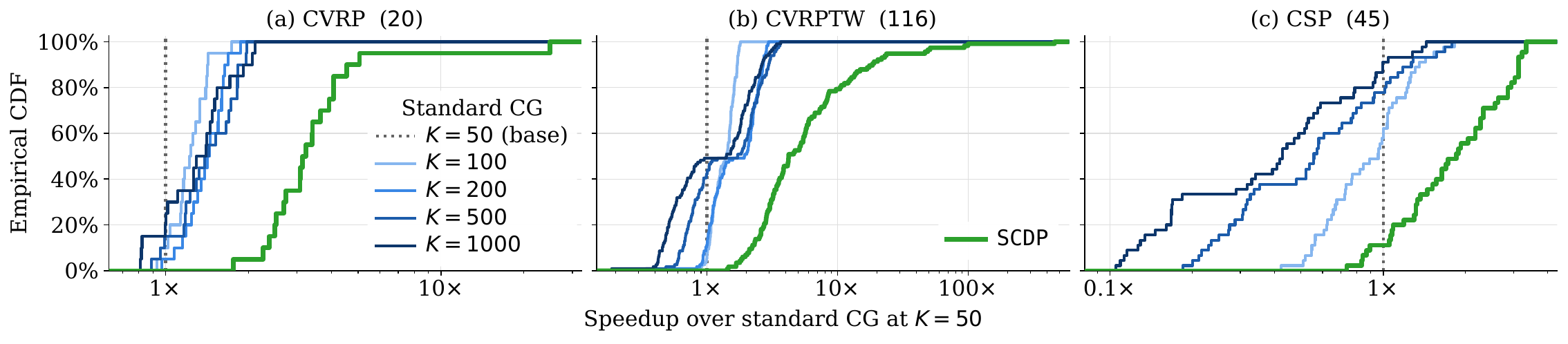}
    \caption{{Empirical distribution of the per-instance speedup over standard CG at $K=50$ on (a) CVRP, (b) CVRPTW, and (c) CSP, for standard CG with larger column caps and for \texttt{SCDP} with $K=1000$, $1000$, and $50$, respectively.} Parentheses give test-set sizes.}
    \label{fig:runtime-cdf}
\end{figure}

\leavevmode{\texttt{SCDP} accelerates CG on all three benchmarks (Table~\ref{tab:main-results-summary}, with per-instance results in Appendix~\ref{app:E_add}). Relative to standard CG with the same pricer and cap, it reduces CG iterations by 69\%, 73\%, and 49\% and total runtime by 63\%, 94\%, and 47\% on CVRP, CVRPTW, and CSP. It also saves 15\% and 29\% points more runtime than the strongest baseline on CVRP and CSP and matches it on CVRPTW.
\texttt{SCDP} accelerates every instance that standard CG needs at least 5\,s to solve, reducing its runtime on these instances by 58\%, 78\%, and 51\% on average, and it slows down only some instances solved within 5\,s, where the fixed cost of network inference dominates.
Tuning the column cap neither explains nor reproduces these gains (Figure~\ref{fig:runtime-cdf}). Relative to standard CG at $K=50$, no larger cap lifts the median speedup of standard CG above $2\times$ on CVRP or CVRPTW, and larger caps slow down most CSP instances, whereas \texttt{SCDP} accelerates every routing instance, with median speedups of about $3\times$ on CVRP and above $4\times$ on CVRPTW. {On GAP and GCP, \texttt{SCDP} also attains the lowest total runtime, reducing it by 43\% and 24\%, compared with 38\% for \texttt{ACLPS} and 12\% for \texttt{PDCGM}, the respective strongest baselines (Appendix~\ref{app:E_gen}).}

The strongest baseline is the oracle-dual predictor \texttt{SPARSE} on routing but the stabilization method \texttt{PDCGM} on CSP. We next use this contrast to expose the limitations of both baseline families and to explain how \texttt{SCDP} overcomes them.}

\begin{figure}[htb]
    \centering
    \includegraphics[width=0.9\linewidth]{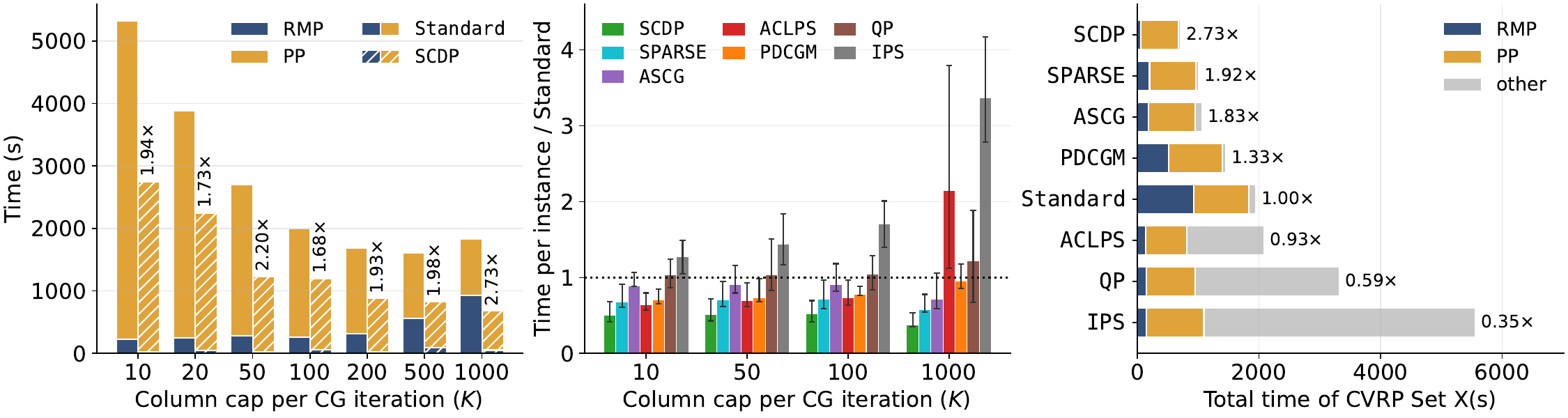}
    \caption{Effect of the column cap on CVRP with \ED\ pricing. \textbf{Left:} Total RMP and PP time of standard CG and \texttt{SCDP} as $K$ varies, with \texttt{SCDP} speedups above each pair. \textbf{Middle:} Per-instance runtime relative to standard CG at the same $K$. \textbf{Right:} Total CG time at $K=1000$, with speedups over standard CG.}
    \label{fig:cvrp}
\end{figure}

\begin{figure}[htb]
    \centering
    \includegraphics[width=0.9\linewidth]{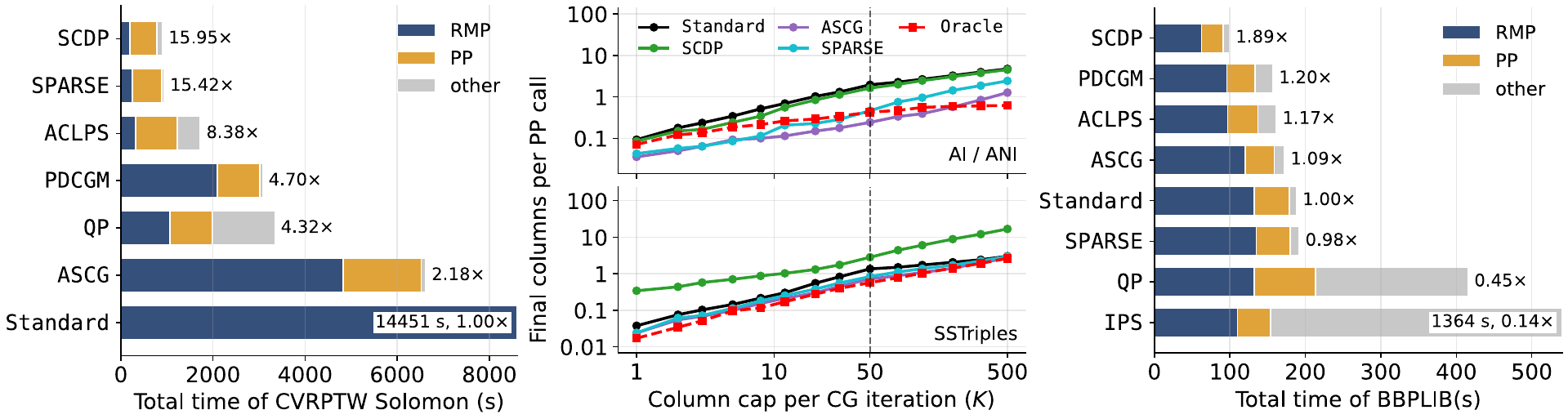}
    \caption{Runtime and column usefulness on CVRPTW and CSP. \textbf{Left:} CVRPTW runtime at $K=1000$. \textbf{Middle:} {Columns retained in the final LP solution per pricing as the cap varies, where \texttt{Oracle} prices at an optimal Lagrange dual.} \textbf{Right:} CSP runtime at $K=50$.}
    \label{fig:csp}
\end{figure}

\noindent{\textbf{Routing: larger column caps favor learned prices.} We deploy the model pretrained at $n=35$ on the CVRP X set with caps from $K=10$ to $1000$ (Figure~\ref{fig:cvrp}). The runtime of standard CG first falls and then rises with $K$, bottoming out between $K=200$ and $500$, because a larger cap reduces RMP iterations and PP time but eventually makes the growing RMP the bottleneck. Compare to standard CG at the same cap, dual stabilization loses its advantage as $K$ grows, with \texttt{ACLPS} going from 36\% faster at $K=10$ to 114\% slower at $K=1000$, whereas learned prices gain, with \texttt{SCDP} going from 50\% to 63\% faster. We attribute this divergence to the high degeneracy of the CVRP master: its RMP duals contain many zero components, so the dominance-based pricer returns short and highly similar routes. Stabilization diversifies these columns by moving the price away from the extreme points of the optimal dual face, but a larger cap achieves the same effect directly, so at large $K$ the added diversity no longer pays for the cost of stabilization, which then becomes slower than standard CG. Oracle-dual predictors instead target the columns of the final LP solution, which a larger cap is more likely to hit. For \texttt{SCDP}, a larger cap adds more of the near-optimal columns at $q_\theta$ that make up its perturbed pricing winners, so the added columns better realize the mean response $u_\tau(q_\theta)$ that defines the trained step, until an excessive cap makes the RMP the bottleneck again.

At $K=1000$, \texttt{SCDP}, \texttt{SPARSE}, and \texttt{ASCG} reduce the 1948\,s of standard CG to 713\,s, 1011\,s, and 1062\,s, and \texttt{PDCGM} (1462\,s) is the only stabilization method faster than standard CG. On CVRPTW (Figure~\ref{fig:csp}, left), \texttt{SCDP} and \texttt{SPARSE} reduce the 14{,}451\,s of standard CG to 905\,s and 937\,s ($15.95\times$ and $15.42\times$), compared with at most $8.38\times$ for stabilization, while \texttt{ASCG} reaches only $2.18\times$ because it slows down severely on a few hard instances. Oracle-dual prediction thus succeeds on routing because pricing at the predicted dual finds more useful columns than pricing at the RMP dual, a condition that does not hold in general.}

\noindent{\textbf{Cutting stock: prices need to stay close to the RMP dual.} CSP violates this condition (Figure~\ref{fig:csp}, right): \texttt{SCDP} achieves $1.89\times$, followed by the stabilization methods \texttt{PDCGM} ($1.20\times$) and \texttt{ACLPS} ($1.17\times$), whereas \texttt{ASCG} ($1.09\times$) and \texttt{SPARSE} ($0.98\times$) barely improve on standard CG. The AI/ANI and SSTriples families are constructed so that optimal solutions consist of tightly packed patterns, as in ANI, where a typical pattern combines one very large item with a few small items that fill the remaining width. Such a pattern prices out only when all of its items are priced consistently, so CG cannot skip ahead to the patterns of the final solution, and pricing at a predicted future dual misprices these combinations even when the prediction is exact: \texttt{Oracle} retains fewer columns in the final LP solution per pricing call than standard CG on both families (Figure~\ref{fig:csp}, middle). \texttt{PDCGM} and \texttt{ACLPS} price near the optimal dual face of the RMP and thus stay consistent with the current columns, which explains why they outperform the learning baselines here. \texttt{SCDP} shares this consistency because its proximal term confines the search to a neighborhood of the RMP dual, and it matches standard CG in final columns per pricing on AI/ANI and exceeds all compared methods on SSTriples.

The two problem classes thus indirectly support both terms of the loss \eqref{eq:anchored-loss}. The term $-D_\tau$ brings in full-pool information beyond the current RMP, giving \texttt{SCDP} a higher ceiling than dual stabilization, while the proximal penalty keeps the predicted price within reach of the current RMP, avoiding the mispricing that limits oracle-dual prediction.}

\begin{figure}[htb]
    \centering
    \includegraphics[width=0.9\linewidth]{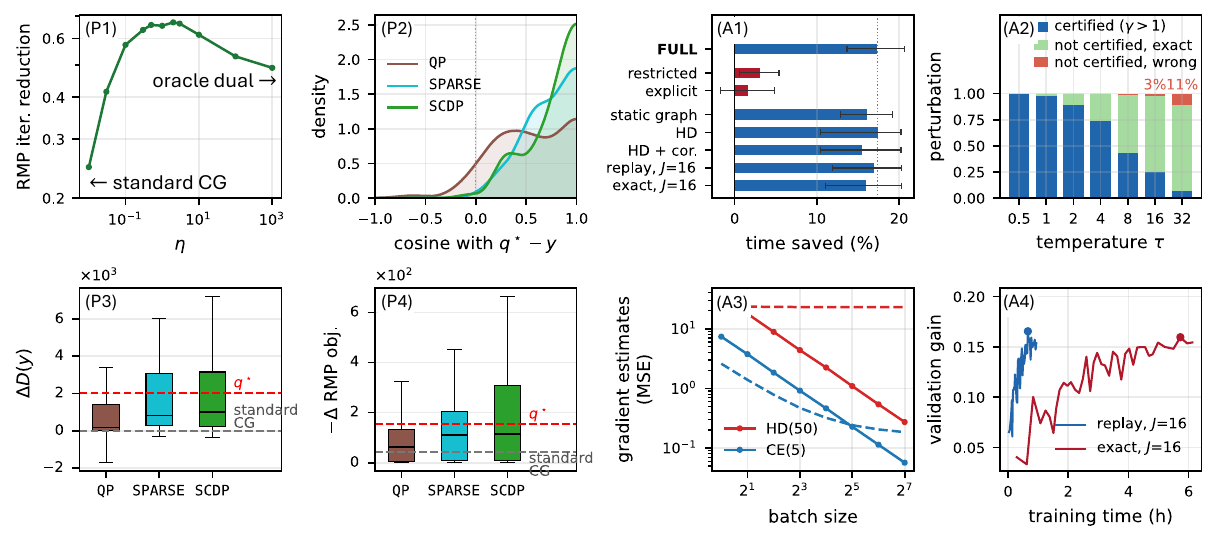}
    \caption{SCDP property analyses (\textbf{P}) and ablation studies (\textbf{A}) on 35-customer CVRP instances. \textbf{(P1)}~CG iteration reduction as $\eta$ in the training loss varies.
    \textbf{(P2)}~Cosine similarity between $q_t-y_t$ and $q^{\star}_t-y_t$.
    \textbf{(P3)}~Lagrangian dual improvement. \textbf{(P4)}~RMP objective decrease after adding columns and re-solving.
    \textbf{(A1)}~CG time saved by the full model and by variants of the objective, endpoint consistency, graph representation, and gradient estimator. \textbf{(A2)}~Coverage of the replay certificate as $\tau$ increases.
    \textbf{(A3)}~Gradient-estimation error versus batch size without (dashed) and with (solid) correction.
    \textbf{(A4)}~Validation gain versus training time for replay and exact perturb-and-MAP.}
    \label{fig:theory}
\end{figure}

\subsection{SCDP properties and ablations}
\label{sec:exp-theory}

\noindent{\textbf{SCDP properties.} We analyze learned SCDPs and ablate our framework on 35-customer CVRP instances (Figure~\ref{fig:theory}). The step size $\eta$ balances the two terms of the loss (P1): a small $\eta$ keeps the search price near the RMP dual, recovering standard CG as $\eta\to0$, whereas a large $\eta$ weakens this anchor in favor of raising $D_\tau$, approaching the oracle dual as $\eta\to\infty$. Intermediate values of $\eta$ yield the largest reduction in CG iterations, so balancing the two terms outperforms either restricting the displacement or weakening the anchor.

Learned SCDP displacements align with the exact step $q_t^\star-y_t$ more closely than those of \texttt{QP} and \texttt{SPARSE}, with cosine similarities concentrated near one (P2). Consistent with the ascent guarantee of Theorem~\ref{thm:scdp-ascent}, which extends to approximate prices through the self-consistency residual \eqref{eq:scdp-inexact-ascent}, \texttt{SCDP} attains the largest median gain in the unsmoothed Lagrangian bound $D$ (P3). {Learned prices raise $D$ and $D_\tau$ in 90.0\% and 92.2\% of these states and meet the strict-ascent condition $\eta\norm{\nabla\ell_t(q_\theta)}<\norm{q_\theta-y_t}$ in 76.8\%, and exact SCDPs raise $D_\tau$ in all states.} Although our theory does not cover primal progress, \texttt{SCDP} also yields the largest median decrease in the RMP objective after one round of column addition (P4).

\noindent\textbf{Ablations.} Removing either core component of SCDP eliminates nearly all of its runtime savings, reducing the CG time saved from about 17\% to below 4\% (A1). Restricting the objective to the RMP dual (restricted) leaves $y_t$ optimal, so the learned price collapses to $q_\theta=y_t$, and an explicit gradient step from $y_t$ (explicit) uses the pricing response at $y_t$, ignoring that the response changes once the price moves. The engineering choices, in contrast, barely matter: the instance-level network of \texttt{SPARSE} (static graph), \HD\ pools, the gradient correction, and exact perturb-and-MAP instead of replay all yield savings within the error bars of the full model, so the advantage of SCDP stems from its objective rather than from a particular architecture or gradient estimator.

The replay certificate of Theorem~\ref{thm:ce-replay} is sufficient but conservative (A2). As $\tau$ grows, fewer perturbations are certified, yet uncertified replays remain mostly exact: incorrect pool winners stay below 1\% up to $\tau=8$, reach 3\% and 11\% only at $\tau=16$ and $32$, and never occur at the training temperature $\tau=4$. For shallow \CE\ pools and dominance-based pools, the error of uncorrected replay stalls at a bias floor, whereas that of the corrected estimator \eqref{eq:corrected-replay-gradient} keeps decreasing with the batch size, as its unbiasedness implies (A3). Because replay and exact perturb-and-MAP estimate the same gradient, they reach comparable validation gains at $J=16$, but replay needs under one hour of training (A4).}

\section{Related Work}
\label{sec:related}
\noindent\textbf{Dual stabilization and learning-augmented column generation.}
Dual stabilization modifies the prices used for pricing when the RMP dual is an unreliable guide to the full master, as can occur under degeneracy. Box and penalty methods restrict or penalize deviations from a stability center \citep{dumerle1999stabilized,benamor2009choice}, while smoothing methods query convex combinations of the RMP dual price and a center \citep{wentges1997weighted,neame2000nonsmooth}. Stabilization parameters can also be adjusted automatically \citep{pessoa2018automation}. More recently, learning has been used throughout CG, including dual prediction for stabilization or warm starts \citep{kraul2023machine,shen2024adaptive,sugishita2024use}, pricing-bound prediction \citep{vaclavik2018accelerating}, learned pricing heuristics \citep{shen2022enhancing}, and column selection \citep{morabit2021machine,chi2022deep,yuan2024reinforcement}. These methods either learn from the restricted master or act on generated columns, whereas we predict dual prices directly through the response of the full column family. {\citet{sugishita2024use} also learn duals from the Lagrangian bound without labels, adapting \citet{nair2018learning}, but predict one dual per instance to warm-start CG stabilized as in \citet{briant2008comparison}. This terminal-dual target is the limit $\eta\to\infty$ of the SCDP, without the anchor at $y_t$.}

\noindent\textbf{Learning from discrete pricing responses.}
Defining the dual prices through full-family pricing responses makes the learning target implicit rather than directly available as a supervised label. Perturbed optimizers provide differentiable signals from discrete solvers by randomizing their costs and differentiating expected responses \citep{berthet2020learning}, with related formulations based on convex regularization, Fenchel--Young losses, and shifted-cost optimization \citep{blondel2020learning,vlastelica2020differentiation,niepert2021implicit,paulus2020gradient}. In CG, however, perturbing individual column scores is impractical because the column family is exponentially large. We instead perturb primitive costs, allowing the pricing solver to provide gradient over the full column family.

\noindent\textbf{Reusing pricing computation across perturbations.}
Estimating gradients from pricing responses requires solving the pricing problem under multiple perturbations, which can be costly for combinatorial pricing. Classical CG reuses search through multiple-column pricing and column pools \citep{luebbecke2005selected}, while labeling and exact dominance retain optimal columns for a nominal pricing objective \citep{irnich2005shortest,righini2006symmetry}. These mechanisms, however, do not guarantee validity across perturbed objectives. Our certified replay identifies when a single pricing pool exactly recovers the responses to multiple perturbations, avoiding repeated combinatorial searches.

\section{Conclusion}
\label{sec:conclusion}

Pricing responses provide a useful learning signal even when the RMP objective stalls. Across routing and cutting stock, using this signal to learn self-consistent dual prices reduces both CG iterations and runtime. The ablations suggest that the main gains come from the Lagrange dual objective and self consistency condition, with limited sensitivity to the graph representation.
Replay achieves comparable training outcomes at substantially lower computational cost.
Future work should examine how these gains translate to complete branch-and-price search, where pricing problems evolve along the search tree.

\subsection*{AI use statement}

In this work, we used generative AI tools to assist in implementing methods (coding assistance) and to assist in the writing of proofs, limited to checking the correctness of proofs that were derived and written by the authors. 
We have not used generative AI tools to generate synthetic data sets, help develop theoretical models or conceptual frameworks, formulate mathematical claims, provide critical ingredients for proving mathematical claims, propose or refine hypotheses, design or provide feedback on research methodology or experiments, assist with translation, or interpret results, and cleaning and reformatting datasets and qualitative or thematic data analysis are not applicable to this work. Additionally, we used generative AI tools to edit the paper to improve readability, including polishing the language and correcting grammar. We have manually reviewed all language edits suggested by the LLM to ensure that they did not alter the meaning of the text. AI-assisted code was reviewed by the authors and validated through testing and by checking that the reported results are reproducible. We take responsibility for the final content of this work, including text, claims or artifacts produced with the aid of generative AI.

\subsection*{Reproducibility statement}
To ensure the reproducibility of our research, we open-source our code at~\url{https://anonymous.4open.science/r/SCDP_CG-FC18/README.md}. A detailed README.md file offers step-by-step instructions for setting up the computational environment and executing the experiments described in this paper. Our full evaluation methodology, experimental
setup, datasets, and computational environment are described in Appendix~\ref{app:E}.



\bibliography{references}
\bibliographystyle{iclr2026_conference}

\appendix
\appendixnumbering
\newpage 

\section{The Normalized Master and the Full Dual}
\label{app:A}

This appendix supports Section~\ref{sec:master}. It states what the weight bound $U$ has to satisfy, proves the properties of the full dual $D$ used there, and gives two settings in which a valid bound is easy to find.

\subsection{Derivation of the Lagrange dual function}
\label{app:lagrange_dual_function}
Relaxing the coupling constraints of \eqref{eq:master} using dual prices $q$, while retaining nonnegativity and the weight constraint, gives
\[
D(q)=b^\T q+
\min_{\substack{w\ge0\\ \sum_{x\in\cR_0}w_x=U}}
\sum_{x\in\cR_0}(c_x-q^\T a_x)w_x.
\]
For fixed $q$, the inner problem minimizes a linear function over a scaled simplex. A minimizer assigns all weight $U$ to a column of minimum reduced cost, yielding \eqref{eq:full-dual}. Since $\cR_0$ is finite, $D$ is the minimum of finitely many affine functions of $q$ and is therefore finite, concave, and piecewise affine

\subsection{A valid weight bound}
\label{app:normalization}

Section~\ref{sec:master} asks for a bound $U>0$ with two properties:
\begin{enumerate}[label=(\alph*),leftmargin=*,itemsep=1pt,topsep=2pt]
\item adding $\sum_{x\in\cR}w_x\le U$ to \eqref{eq:raw-master} leaves the optimal value $P$ unchanged;
\item every RMP solved by the algorithm stays feasible under the same constraint.
\end{enumerate}
Property (a) is what makes $D$ a valid bound, and it is all that Section~\ref{sec:objective} uses. Property (b) matters only if CG is run on the normalized master, that is, on the RMP with the empty column and the weight row added.

\begin{proposition}[Normalized master and full dual]
\label{prop:A1-normalization}
Let $U$ satisfy (a). Then:
\begin{enumerate}[label=(\roman*),leftmargin=*,itemsep=1pt,topsep=2pt]
\item setting $w_0=U-\sum_{x\in\cR}w_x$ maps the feasible solutions of \eqref{eq:raw-master} that obey $\sum_{x\in\cR}w_x\le U$ one-to-one onto the feasible solutions of \eqref{eq:master}, keeps every objective value, and makes the optimal value of \eqref{eq:master} equal to $P$;
\item $D$ is finite, concave, and piecewise affine, and $b-Ua_{x_q}$ is a subgradient of $D$ at $q$ whenever $x_q$ attains the minimum in \eqref{eq:full-dual};
\item $\max_qD(q)=P$. In particular $D(q)\le P$ at every price, so one pricing call returns a valid lower bound on $P$.
\end{enumerate}
\end{proposition}

\begin{proof}
(i) Take $w\ge0$ with $\sum_{x\in\cR}a_xw_x=b$ and $\sum_{x\in\cR}w_x\le U$, and set $w_0=U-\sum_{x\in\cR}w_x\ge0$. The empty column has $a_0=0$ and $c_0=0$, so the coupling rows and the objective are unchanged, while the weight row now holds with equality. Going back, dropping $w_0$ from a feasible solution of \eqref{eq:master} leaves a solution of \eqref{eq:raw-master} with $\sum_{x\in\cR}w_x=U-w_0\le U$ and the same objective value. The two maps invert each other, so the optimal value of \eqref{eq:master} is the optimal value of \eqref{eq:raw-master} under the extra bound, which is $P$ by (a).

(ii) Each column contributes an affine function $q\mapsto b^\T q+U(c_x-q^\T a_x)$, and $D$ is the smallest of finitely many of them, hence finite, concave, and piecewise affine. If $x_q$ attains the minimum at $q$, then for any $q'$,
\[
D(q')\;\le\;b^\T q'+U\big(c_{x_q}-q'^\T a_{x_q}\big)\;=\;D(q)+\big(b-Ua_{x_q}\big)^\T(q'-q),
\]
which is the subgradient inequality for the concave function $D$.

(iii) Given the coupling rows of \eqref{eq:master} the multipliers $q$ and the weight row the multiplier $\nu$, the LP dual is
\[
\max_{q,\nu}\Big\{b^\T q+U\nu:\ c_x-q^\T a_x\ge\nu\ \text{ for all } x\in\cR_0\Big\}.
\]
For a fixed $q$, the best choice is $\nu=\min_{x\in\cR_0}(c_x-q^\T a_x)$, and substituting it turns the dual into $\max_qD(q)$. By (i) the problem \eqref{eq:master} is feasible with finite optimal value $P$, so strong duality gives $\max_qD(q)=P$.
\end{proof}

Nothing in the proof uses the full family: the same statement holds for any subfamily $\mathcal S\subseteq\mathcal R$, with $P$ replaced by the optimal value of the master over $\mathcal S$. This is what property (b) is about. If the bound is strictly redundant, meaning that every feasible solution of the RMP satisfies $\sum_xw_x<U$, then the empty column always carries weight, complementary slackness makes the dual of the weight row zero, and the two restricted masters have the same dual prices. CG then produces the same $y_t$ whichever of the two it solves.

\subsection{Two settings with an easy bound}
\label{app:normalization-examples}

\paragraph{Set-partitioning masters.} Let $a_x\in\{0,1\}^m$, let every column cover at least one row, and let $b=\one$. Every feasible $w$, for the full master and for any restricted master, satisfies
\[
\sum_xw_x\;\le\;\sum_x\big(\one^\T a_x\big)w_x\;=\;\one^\T b\;=\;m .
\]
Any $U\ge m$ therefore has both properties, and any $U>m$ is strictly redundant, so the remark above applies at every iteration.

\paragraph{Masters with positive costs.} Let $c_x\ge c_{\min}>0$ for every column, and let $\bar P$ be the optimal value of the initial RMP. A solution with objective value $v$ has $\sum_xw_x\le v/c_{\min}$. RMP values do not increase as columns are added, so every RMP, and \eqref{eq:raw-master} itself, has an optimal solution with $\sum_xw_x\le\bar P/c_{\min}$. Any $U\ge\bar P/c_{\min}$ therefore has both properties. Such a bound need not be strictly redundant, and for other masters a valid bound has to be checked separately.

\section{Perturbed Pricing}
\label{app:B}

Throughout, $\bar c_x(q)=c_x-q^\T a_x$ is the reduced cost of column $x$ at $q$, and
\[
\phi(q,\epsilon)=\min_{x\in\cR_0}\big\{\bar c_x(q)-\tau z_x^\T\epsilon\big\},
\qquad\text{so that}\qquad
D_\tau(q)=b^\T q+U\,\E_\epsilon\big[\phi(q,\epsilon)\big].
\]
We write $A_{\max}=\max_{x\in\cR_0}\norm{a_x}_2$ for the largest norm of a coefficient vector. Beyond the assumptions listed in Proposition~\ref{prop:oracle-gradient}, we assume that $\epsilon$ has a density and a finite first moment. The uniform law on $[-1,1]^d$ used in the experiments has both.

\subsection{Proof of Proposition~\ref{prop:oracle-gradient}}
\label{app:gradient}

\begin{proof}
Fix $q$. Two distinct columns $x\ne x'$ tie when
\[
\tau\,(z_x-z_{x'})^\T\epsilon=\bar c_x(q)-\bar c_{x'}(q).
\]
The representations are distinct, so the left-hand side is a nonzero linear function of $\epsilon$ and the tie happens only on a hyperplane in $\R^d$. A hyperplane has probability zero under a density, and there are finitely many pairs of columns, so with probability one no two columns tie. The same argument applies inside any subfamily, which is what makes the pool winner unique as well.

For each $\epsilon$, the map $q\mapsto\phi(q,\epsilon)$ is the smallest of finitely many affine functions, hence concave, and $|\phi(q,\epsilon)|\le\max_x|\bar c_x(q)|+\tau\max_x\norm{z_x}_2\norm{\epsilon}_2$, which is integrable. An expectation of concave functions is concave.

Every $\phi(\cdot,\epsilon)$ is Lipschitz with constant $A_{\max}$, because the affine pieces have slopes $-a_x$. When the winner at $(q,\epsilon)$ is unique it stays the winner in a neighbourhood of $q$, where $\phi(\cdot,\epsilon)$ is affine with gradient $-a_{x(q,\epsilon)}$. Fix a direction $h$. As $s\downarrow0$ the quotients $[\phi(q+sh,\epsilon)-\phi(q,\epsilon)]/s$ converge almost surely to $-a_{x(q,\epsilon)}^\T h$ and never exceed $A_{\max}\norm{h}_2$, so dominated convergence gives the directional derivative $\big(b-U\,\E[a_{x(q,\epsilon)}]\big)^\T h$ for $D_\tau$ at $q$. This is linear in $h$, and a finite concave function whose directional derivatives are linear at a point is differentiable there. Hence $\nabla D_\tau(q)=b-u_\tau(q)$.
\end{proof}

A differentiable concave function on $\R^m$ has a continuous gradient, so the mean coupling response $u_\tau=b-\nabla D_\tau$ is continuous in $q$, as Figure~\ref{fig:core-idea}, B2 draws.

\subsection{The sample-average estimate}
\label{app:mc}

Let $\epsilon_1,\dots,\epsilon_J$ be independent copies of $\epsilon$. The vectors $Ua_{x(q,\epsilon_j)}$ are then independent, have mean $u_\tau(q)$ by Proposition~\ref{prop:oracle-gradient}, and are bounded in norm by $UA_{\max}$. For the estimate $\hat g$ of \eqref{eq:mc-gradient} this gives
\begin{equation*}
    \begin{aligned}
        \E[\hat g]=\frac{q-y_t}{\eta}-&b+u_\tau(q)=\nabla\ell_t(q), \qquad \Cov(\hat g)=\frac1J\Cov\big(Ua_{x(q,\epsilon)}\big),\\
&\E\norm{\hat g-\nabla\ell_t(q)}_2^2\le\frac{U^2A_{\max}^2}{J}.\\
    \end{aligned}
\end{equation*}
When an update is formed, the recorded state $s_t$ and the parameters $\theta$ are fixed, and no gradient runs through the process that produced the state. The price $q=q_\theta(s_t)$ and the Jacobian $\partial q_\theta(s_t)/\partial\theta$ are then deterministic, so
\[
\E\Big[\big(\partial q_\theta(s_t)/\partial\theta\big)^{\T}\hat g\Big]
=\big(\partial q_\theta(s_t)/\partial\theta\big)^{\T}\nabla\ell_t\big(q_\theta(s_t)\big)
=\nabla_\theta\,\ell_t\big(q_\theta(s_t)\big),
\]
and averaging over the finitely many recorded states gives an unbiased estimate of the gradient of the training objective $\ell_{t}$. The same holds for any other unbiased estimate of $\nabla\ell_t(q)$, in particular for the replay estimate of Theorem~\ref{thm:ce-replay} and the corrected estimate of Proposition~\ref{prop:unbiased-pool-correction}.

\subsection{What smoothing costs}
\label{app:smoothing}

Write $W=\E\big[\max_{x\in\cR_0}z_x^\T\epsilon\big]$ for the width of the perturbation over the column family. Since the empty column has $z_0=0$, $W\ge0$, and $W$ is finite because $\epsilon$ is integrable. Under the normalization $\norm{\epsilon}_\infty\le1$, we have $W\le\max_{x\in\cR}\norm{z_x}_1$.

\begin{proposition}[Smoothing error]
\label{prop:B1-smoothing}
For every price $q$,
\[
D(q)-\tau UW\;\le\;D_\tau(q)\;\le\;D(q),
\]
so $D_\tau(q)\le P$ as well, and $P-\tau UW\le\sup_qD_\tau(q)\le P$.
\end{proposition}

\begin{proof}
Fix $q$ and let $x_q$ minimize $\bar c_x(q)$ over $\cR_0$. For the upper bound, $\phi(q,\epsilon)\le\bar c_{x_q}(q)-\tau z_{x_q}^\T\epsilon$ for every $\epsilon$, and $\epsilon$ has zero mean, so $\E\phi(q,\epsilon)\le\bar c_{x_q}(q)$. For the lower bound, $\phi(q,\epsilon)\ge\bar c_{x_q}(q)-\tau\max_{x}z_x^\T\epsilon$, and taking expectations subtracts $\tau W$. Multiplying by $U$ and adding $b^\T q$ gives the two inequalities, and Proposition~\ref{prop:A1-normalization}(iii) turns them into the statement about $P$.
\end{proof}

Every value $D_\tau(q)$ is therefore still a lower bound on $P$, and maximizing $D_\tau$ instead of $D$ gives away at most $\tau UW$. This is the cost proportional to $\tau$.

\section{Self-Consistent Dual Prices}
\label{app:C}

This appendix proves Theorem~\ref{thm:scdp-ascent} and the two statements made there about a learned price, which meets the self-consistency condition only approximately.
Throughout, $D_\tau$ is concave and differentiable, $\eta>0$, and $\ell_t$ is the loss of Eq.\eqref{eq:anchored-loss}, so that
\[
\nabla\ell_t(q)=\frac{q-y_t}{\eta}-\nabla D_\tau(q).
\]
Concavity gives the inequality used in both proofs,
\begin{equation}
\label{eq:C-concavity}
D_\tau(q')\;\le\;D_\tau(q)+\nabla D_\tau(q)^\T(q'-q)
\qquad\text{for all } q,q'\in\R^m.
\end{equation}

\subsection{Proof of Theorem~\ref{thm:scdp-ascent}}
\label{app:scdp}

\begin{proof}
The loss $\ell_t$ adds the convex function $-D_\tau$ to the $(1/\eta)$-strongly convex quadratic $\norm{q-y_t}^2/(2\eta)$, so it is $(1/\eta)$-strongly convex, finite, and coercive, and it has exactly one minimizer. It is also convex and differentiable, so a price minimizes $\ell_t$ exactly when $\nabla\ell_t(q)=0$, which is the self-consistency condition \eqref{eq:consistency}. That condition therefore has the single solution $q_t^\star$.

Apply \eqref{eq:C-concavity} at $q=q_t^\star$ and $q'=y_t$. Self-consistency gives $\nabla D_\tau(q_t^\star)=(q_t^\star-y_t)/\eta$, so
\[
D_\tau(y_t)\;\le\;D_\tau(q_t^\star)+\frac1\eta(q_t^\star-y_t)^\T(y_t-q_t^\star)
\;=\;D_\tau(q_t^\star)-\frac{\norm{q_t^\star-y_t}^2}{\eta},
\]
which is \eqref{eq:scdp-sufficient-ascent}.
If $q_t^\star=y_t$ then \eqref{eq:consistency} gives $\nabla D_\tau(y_t)=0$; conversely, if $\nabla D_\tau(y_t)=0$ then $y_t$ solves \eqref{eq:consistency} and is the only solution. For a differentiable concave function, $\nabla D_\tau(y_t)=0$ says exactly that $y_t$ maximizes $D_\tau$. So the ascent in \eqref{eq:scdp-sufficient-ascent} is strictly positive unless $y_t$ already maximizes $D_\tau$.
\end{proof}

The SCDP is the proximal point of $-D_\tau$ at $y_t$ with parameter $\eta$ \citep{moreau1965proximite,rockafellar1976monotone}. Being the maximizer of $D_\tau(q)-\norm{q-y_t}^2/(2\eta)$ already gives $D_\tau(q_t^\star)-D_\tau(y_t)\ge\norm{q_t^\star-y_t}^2/(2\eta)$, using the gradient at $q_t^\star$ doubles it.

The ascent also carries over to the unsmoothed bound $D$. Theorem~\ref{thm:scdp-ascent} with Proposition~\ref{prop:B1-smoothing} gives
\[
D(q_t^\star)\;\ge\;D_\tau(q_t^\star)\;\ge\;D_\tau(y_t)+\frac{\norm{q_t^\star-y_t}^2}{\eta}\;\ge\;D(y_t)+\frac{\norm{q_t^\star-y_t}^2}{\eta}-\tau UW,
\]
so the SCDP improves the Lagrangian bound whenever it moves far enough, $\norm{q_t^\star-y_t}^2>\eta\tau UW$.

\subsection{Learned prices}
\label{app:scdp-inexact}

A learned price $q_\theta$ solves \eqref{eq:consistency} only approximately, and the residual $\nabla\ell_t(q_\theta)$ controls both how far it is from $q_t^\star$ and how much improvement it achieves.

\begin{proposition}[Inexact self-consistency]
\label{prop:C1-inexact}
For every price $q$,
\begin{enumerate}[label=(\roman*),leftmargin=*,itemsep=1pt,topsep=2pt]
\item $\norm{q-q_t^\star}\le\eta\,\norm{\nabla\ell_t(q)}$;
\item $D_\tau(q)-D_\tau(y_t)\;\ge\;\dfrac{\norm{q-y_t}^2}{\eta}-\nabla\ell_t(q)^\T(q-y_t)\;\ge\;\norm{q-y_t}\Big(\dfrac{\norm{q-y_t}}{\eta}-\norm{\nabla\ell_t(q)}\Big)$.
\end{enumerate}
\end{proposition}

\begin{proof}
(i) Strong convexity of $\ell_t$ with modulus $1/\eta$ gives $\big(\nabla\ell_t(q)-\nabla\ell_t(q_t^\star)\big)^\T(q-q_t^\star)\ge\norm{q-q_t^\star}^2/\eta$. The residual vanishes at $q_t^\star$, so the Cauchy--Schwarz inequality leaves $\norm{\nabla\ell_t(q)}\,\norm{q-q_t^\star}\ge\norm{q-q_t^\star}^2/\eta$, which is the claim when $q\ne q_t^\star$ and is trivial otherwise.

(ii) By the definition of the loss, $\nabla D_\tau(q)=(q-y_t)/\eta-\nabla\ell_t(q)$. Putting this into \eqref{eq:C-concavity} with $q'=y_t$ gives
\[
D_\tau(y_t)\;\le\;D_\tau(q)-\frac{\norm{q-y_t}^2}{\eta}+\nabla\ell_t(q)^\T(q-y_t),
\]
which rearranges to the first inequality; Cauchy--Schwarz gives the second.
\end{proof}

With $q=q_\theta$, item (ii) becomes
\begin{equation}
    D_\tau(q_{\theta})-D_\tau(y_t)
    \geq
    \frac{\|q_{\theta}-y_t\|^2}{\eta}
    -\nabla\ell_t(q_{\theta})^\top(q_{\theta}-y_t).
    \label{eq:scdp-inexact-ascent}
\end{equation}
The second form shows that $\eta\norm{\nabla\ell_t(q_\theta)}<\norm{q_\theta-y_t}$ is enough for strict ascent. Item (i) is the distance bound. At $q=q_t^\star$, the residual vanishes and (ii) becomes \eqref{eq:scdp-sufficient-ascent}.

In a run, $\nabla\ell_t(q)$ is known only through an estimate such as $\hat g$ in \eqref{eq:mc-gradient}. By Jensen's inequality, $\E\norm{\hat g}\ge\norm{\nabla\ell_t(q)}$, so a sample residual overstates the true one on average. Checking the ascent condition from a single sample would need a variance estimate as well.

\section{Pool Replay}
\label{app:D}

This appendix proves Theorem~\ref{thm:ce-replay}, explains how the two quantities in its condition are obtained during a search, and proves Proposition~\ref{prop:unbiased-pool-correction} together with the covariance that the correction pays for.

Throughout, the price $q$ and the RMP dual price $y_t$ are fixed, we abbreviate $\bar c_x=\bar c_x(q)$, and the pool $\cP\subseteq\cR_0$ is fixed before any perturbation is drawn. For a perturbation $\epsilon$, the two winners are
\[
x(\epsilon)\in\argmin_{x\in\cR_0}\big\{\bar c_x-\tau z_x^\T\epsilon\big\}
\qquad\text{and}\qquad
\hat x(\epsilon)\in\argmin_{x\in\cP}\big\{\bar c_x-\tau z_x^\T\epsilon\big\},
\]
and both are unique with probability one (Appendix~\ref{app:gradient}). We keep the normalization $\norm{\epsilon}_\infty\le1$.

\subsection{Proof of Theorem~\ref{thm:ce-replay}}
\label{app:ce}

Everything follows from one deterministic statement: if no omitted column can close the gap $\Delta$ under a given perturbation, the two winners agree for that perturbation.

\begin{lemma}[Coincidence]
\label{lem:D1-coincidence}
Let $\cP$, $x_q\in\cP$, and $\Delta$ be as in \eqref{eq:pool}, and let $\epsilon$ satisfy $\tau\,(z_x-z_{x_q})^\T\epsilon<\Delta$ for every $x\notin\cP$. Then no column outside $\cP$ attains the minimum over $\cR_0$, so $\hat x(\epsilon)=x(\epsilon)$ whenever that minimizer is unique. If $\cP=\cR_0$, the two winners agree for every $\epsilon$.
\end{lemma}

\begin{proof}
If $\cP=\cR_0$ the two problems are the same. Otherwise take $x\notin\cP$. The pool bound \eqref{eq:pool} gives $\bar c_x\ge\bar c_{x_q}+\Delta$, so
\[
\big(\bar c_x-\tau z_x^\T\epsilon\big)-\big(\bar c_{x_q}-\tau z_{x_q}^\T\epsilon\big)
\;\ge\;\Delta-\tau\,(z_x-z_{x_q})^\T\epsilon\;>\;0 .
\]
Every omitted column is therefore strictly worse than $x_q$, which lies in the pool, so the minimum over $\cR_0$ is attained inside $\cP$, where it is the minimum over $\cP$.
\end{proof}

\begin{proof}[Proof of Theorem~\ref{thm:ce-replay}]
For an omitted column $x$ and any $\epsilon$ with $\norm{\epsilon}_\infty\le1$, H\"older's inequality gives
\[
(z_x-z_{x_q})^\T\epsilon\;\le\;\norm{z_x-z_{x_q}}_1\norm{\epsilon}_\infty\;\le\;R .
\]
If $\Delta>\tau R$, the hypothesis of Lemma~\ref{lem:D1-coincidence} holds for every perturbation that can occur, so $\hat x(\epsilon)=x(\epsilon)$ almost surely.
\end{proof}

Because the pool is fixed before sampling, the replays $\hat x(\epsilon_1),\dots,\hat x(\epsilon_J)$ are functions of independent perturbations, hence independent. Under the condition of the theorem each one equals $x(\epsilon_j)$ almost surely, so the replay estimator $\hat g_\cP$ coincides with $\hat g$ of \eqref{eq:mc-gradient}, and it has the mean and the covariance computed in Appendix~\ref{app:mc}. One search then does the work of $J$.

\subsection{Getting the gap and the radius}
\label{app:ce-remarks}

\paragraph{Other perturbation laws.} H\"older's inequality holds for any norm and its dual norm. If $\dnorm{\epsilon}\le B$ almost surely and $R$ bounds $\norm{z_x-z_{x_q}}$ over the omitted columns, the same proof gives exact replay under $\Delta>\tau BR$. Replacing $(\epsilon,\tau)$ by $(\epsilon/B,\tau B)$ changes no perturbed reduced cost.

\paragraph{The radius.} $R$ bounds the distance from $x_q$ to the columns \emph{outside} the pool, and the largest distance seen inside the pool cannot take its place. For binary representations,
\[
\norm{z_x-z_{x_q}}_1=\one^\T z_x+\one^\T z_{x_q}-2z_{x_q}^\T z_x\;\le\;\one^\T z_x+\one^\T z_{x_q},
\]
so any bound on the number of primitives a column may use gives a valid $R$. The exact maximum over $\cR$ is itself a pricing problem with modified primitive costs, and any upper bound on it may be used instead. Putting the empty column in the pool, which is free, removes the term $\norm{z_0-z_{x_q}}_1=\one^\T z_{x_q}$ from the maximum.

\paragraph{A stopping rule.} Let $\cP_1\subseteq\cP_2\subseteq\cdots$ be the pools after successive enumeration depths, with gaps $\Delta_1,\Delta_2,\dots$ that satisfy \eqref{eq:pool} for their own pool. A bound that holds for every column outside $\cP_k$ also holds outside any larger pool, so the running maximum $\max_{k'\le k}\Delta_{k'}$ is a valid gap at depth $k$ and never decreases. The radius may likewise be kept from an earlier depth. Once $\Delta>\tau R$ holds it keeps holding, so the enumeration can test it as it goes and stop at the first depth that passes. A search that reaches the depth limit $L$ first leaves the pool uncertified, and the gradient correction takes over.

\subsection{What an uncertified pool costs}
\label{app:pool-bias}

Write $\Gamma=\max_{x,x'\in\cR_0}\norm{a_x-a_{x'}}_2$ for the largest distance between two coefficient vectors, and
\[
\rho_\cP=\Pr\big(a_{\hat x(\epsilon)}\ne a_{x(\epsilon)}\big)
\]
for the chance that replay and full pricing return different coefficient vectors, which is at most the chance that they return different columns. Under the condition of Theorem~\ref{thm:ce-replay}, $\rho_\cP=0$, for \ED\ and \HD\ pools nothing bounds it.

\begin{lemma}[Bias of uncorrected replay]
\label{lem:D2-bias}
For a fixed pool $\cP$, the replay estimator satisfies
\[
\E[\hat g_\cP]-\nabla\ell_t(q)=U\,\E\big[a_{\hat x(\epsilon)}-a_{x(\epsilon)}\big],
\qquad
\norm{\E[\hat g_\cP]-\nabla\ell_t(q)}_2\;\le\;U\,\Gamma\,\rho_\cP,
\]
and neither expression depends on $J$.
\end{lemma}

\begin{proof}
Taking expectations in the definition of $\hat g_\cP$ gives $\E[\hat g_\cP]=(q-y_t)/\eta-b+U\,\E[a_{\hat x(\epsilon)}]$ for every $J$, while Proposition~\ref{prop:oracle-gradient} gives $\nabla\ell_t(q)=(q-y_t)/\eta-b+U\,\E[a_{x(\epsilon)}]$. Subtracting the two leaves the identity. For the bound, move the norm inside the expectation; driven by the same $\epsilon$, the difference is zero unless the two coefficient vectors differ, and at most $\Gamma$ when they do.
\end{proof}

More replays shrink the sampling error but not this bias, which is the gap that gradient correction closes. For a fixed pool, $\hat g_\cP$ is the exact gradient of the loss obtained by replacing $\cR_0$ with $\cP$ in $D_\tau$. Rebuilding the pool at every price would make the update directions gradients of different restricted losses, and in general of no single objective, which is another reason to keep the full-family loss $\ell_t$ as the target.

\subsection{Proof of Proposition~\ref{prop:unbiased-pool-correction}}
\label{app:correction}

\begin{proof}[Proof of Proposition~\ref{prop:unbiased-pool-correction}]
Write $\mathcal E=(\epsilon_1,\dots,\epsilon_J)$ and
\[
V=\frac1J\sum_{j=1}^JC_j+F_I-C_I,
\qquad\text{so that}\qquad
\widehat g_{\mathrm{corr}}=\frac{q-y_t}{\eta}-b+UV .
\]
The pool is fixed before sampling, so $C_j$ and $F_j$ depend on $\epsilon_j$ alone and the pairs $(F_j,C_j)$ are independent copies of one pair $(F,C)$. The index $I$ is uniform and independent of $\mathcal E$, so
\[
\E[V\mid\mathcal E]=\frac1J\sum_{j=1}^JC_j+\frac1J\sum_{j=1}^J(F_j-C_j)=\frac1J\sum_{j=1}^JF_j .
\]
By Proposition~\ref{prop:oracle-gradient}, $U\,\E[F_j]=u_\tau(q)$, hence $\E[\widehat g_{\mathrm{corr}}]=(q-y_t)/\eta-b+u_\tau(q)=\nabla\ell_t(q)$.
\end{proof}

The proof does not rely no optimality property of the pool and no bound on the omitted columns. It dependents on two things: the exact solve at $(q,\epsilon_I)$ must run on the same column family, the same primitive representation, and the same perturbation law that define $D_\tau$, since otherwise $U\,\E[F]\ne u_\tau(q)$, and the pool must not depend on the perturbations, which is why any enlargement of it waits until the estimate has been formed.
What the correction costs is variance.

\begin{proposition}[Covariance of the corrected estimate]
\label{prop:D4-covariance}
Let $F$ and $C$ be the two winners under one fresh perturbation. Then
\[
\Cov\big(\widehat g_{\mathrm{corr}}\big)
=U^2\left[\frac1J\Cov(F)+\Big(1-\frac1J\Big)\Cov(F-C)\right],
\qquad
\operatorname{tr}\Cov(F-C)\;\le\;\Gamma^2\rho_\cP .
\]
\end{proposition}

\begin{proof}
Keep the notation of the previous proof and write $H_j=F_j-C_j$ with average $\bar H$. Given $\mathcal E$, the vector $V$ is a constant plus $H_I$ with $I$ uniform, so its conditional covariance is the empirical covariance of $H_1,\dots,H_J$ with denominator $J$, whose expectation over independent copies is $(1-1/J)\Cov(F-C)$. The conditional mean $J^{-1}\sum_jF_j$ averages $J$ independent copies of $F$, so its covariance is $\Cov(F)/J$. Adding the two, as the law of total covariance prescribes, and multiplying by $U^2$ gives the formula. For the trace bound, $\operatorname{tr}\Cov(F-C)\le\E\norm{F-C}_2^2$, and $F-C$ is zero unless the two coefficient vectors differ, which happens with probability $\rho_\cP$ and costs at most $\Gamma^2$.
\end{proof}

The first term is the variance the estimate would have with exact perturbed pricing, and it falls as $1/J$. The second is what the pool adds, and it is governed by the same $\rho_\cP$ that governs the bias in Lemma~\ref{lem:D2-bias}: a pool closer to the full family adds less. Under the condition of Theorem~\ref{thm:ce-replay} it vanishes, $F=C$ almost surely, the correction term disappears, and the estimator is recovered without the extra solve. For an uncertified pool the second term does not shrink with $J$, which is the price of one exact solve per update instead of $J$.

\section{Experiment Details}
\label{app:E}

This appendix supports Sections~\ref{sec:training} and \ref{sec:experiments}.
Algorithm~\ref{alg:train} collects the training loop of Section~\ref{sec:training} and one guided CG iteration. At iteration $t$ the RMP over $\cR_t$ is solved exactly and returns a primal solution $w^t$, a dual price $y_t$, and the value $P_t$. The network proposes $q=q_\theta(s_t)$, and pricing at $q$, exact or heuristic, returns a set of columns. If the iteration is mis-priced, that is, if no returned column with $\bar c_{x}(y_t)<0$, pricing is repeated exactly at $y_t$ to avoid CG stuck. The re-pricing either returns a column with $\bar c_x(y_t)<0$, which is added, or reports $\min_{x\in\cR}\bar c_x(y_t)\ge0$, and CG stops.

\begin{algorithm}[t]
    \caption{Learning SCDPs with pool replay}
    \label{alg:train}
    \begin{algorithmic}[1]
        \small
        \REQUIRE CG states, pricer $\in\{\CE,\ED,\HD\}$, temperature $\tau$, step size $\eta$, perturbations $J$, pool depth $L$
        \STATE $\triangleright$ \textbf{\underline{Training}}
        \FOR{each recorded state $s_t$, with RMP dual $y_t$}
        \STATE $q\leftarrow q_\theta(s_t)$
        \STATE $\cP\leftarrow\BuildPool(q)$
        \STATE draw $J$ perturbations and re-price the pool
        \STATE estimate gradient $\hat g\leftarrow(q-y_t)/\eta-b+\frac{U}{J}\sum_j a_{\hat x(q,\epsilon_j)}$
        \IF{pricer $\ne\CE$ or the pool is uncertified}
        \STATE draw $I$ uniformly from $\{1,\dots,J\}$, solve \eqref{eq:pp} at $(q,\epsilon_I)$
        \STATE correct gradient $\hat g\leftarrow\hat g+U\big(a_{x(q,\epsilon_I)}-a_{\hat x(q,\epsilon_I)}\big)$
        \ENDIF
        \STATE update $\theta$ by backpropagating $\hat g$ through $q_\theta$
        \ENDFOR
        \STATE $\triangleright$ \textbf{\underline{Deploying}}
        \STATE solve the RMP over $\cR_t$ for $y_t$, predict $q\leftarrow q_\theta(s_t)$, and solve \eqref{eq:pp} at $q$, add the returned columns
        \STATE if there are none column with negative reduced cost at $y_t$, price exactly at $y_t$ and either add columns or stop with an optimal LP solution
    \end{algorithmic}
\end{algorithm}

\subsection{Baselines}
\label{app:baselines}

Every baseline runs inside this same loop, with the same pricer, the same column cap per CG iteration $K$, so the only difference is the price at which pricing is called.

\paragraph{Adaptive dual stabilization.} \texttt{QP} prices at the minimum-norm point of the optimal dual face of the RMP, which removes the dependence on the vertex the simplex method happens to return; that point comes from a quadratic program over the face. \texttt{IPS} \citep{rousseau2007interior} prices at an interior point of the optimal dual face, built from several extreme points of the face. \texttt{ACLPS} \citep{pessoa2018automation} combines smoothing with a directional penalty and tunes the stabilization parameters during the run. \texttt{PDCGM} \citep{gondzio2016large} prices at a well-centered suboptimal primal--dual solution of the RMP produced by an interior point method, and tightens its tolerance as the bound gap closes. If the original author reported parameters, we use those parameters. Otherwise, we conduct a grid search to find the most suitable parameters on the validation set. The specific parameter configurations are as follows:

\begin{enumerate}
    \item \texttt{QP} has no parameter of its own: the dual face is read off the current basis and the quadratic program is solved once per iteration.
    \item \texttt{IPS} averages $20$ extreme points, obtained by maximizing and minimizing ten linear functions whose coefficients are drawn uniformly from $[0,1]$, which is the number of points the original uses.
    \item \texttt{ACLPS} starts at one half and moves by $1/10$ after every iteration, in the direction the subgradient of the last separation point indicates, and is capped at $0.95$.
    \item \texttt{PDCGM} solves the master by a barrier method without crossover to a relative tolerance of $\min\{0.5,\ \text{gap}/10\}$, the values the authors recommend, and hands over to standard CG once the valid gap falls below $10^{-6}$.
\end{enumerate}

\paragraph{Learning-based baselines.} \texttt{SPARSE} \citep{kraul2023machine} predicts dual values with a supervised model and stabilizes CG with them. \texttt{ASCG} \citep{shen2024adaptive} learns to adjust the stabilization parameter along the run. Both are trained on the same instances as our network and are trained until their loss stabilizes.

\paragraph{\texttt{SPARSE}} keeps the original's network shape. Its inputs describe the instance alone. The original's five features for CSP (rank and size of an item, its demand share, and the extreme sizes) have no routing counterpart, so for CVRP and CVRPTW we we use ten: the rank of a customer's depot distance and that distance relative to the largest, demand over capacity and demand share, the smallest and the average depot distance relative to the largest, a fleet density, and the average distance to the one, three and five nearest customers relative to the depot distance. The original's monotone post-processing is kept for CSP, where item sizes order the duals, so we dropped it for CVRP and CVRPTW, where no such order exists. Labels are the optimal dual of the last certified iteration of a standard CG run, as the Gurobi solver returns it. We keep the center of a box of width $0.1$, and the pricer receives the penalized master's dual. The width is kept while a call adds a new column and halved when it does not, and the box is removed once it has been halved three times for routing and five times for cutting stock, as the authors recommend. After removing the box, \texttt{SPARSE} runs as standard CG.

\paragraph{\texttt{ASCG}} keeps the original's network, trained with Adam at step size $10^{-4}$ for up to 1{,}000 epochs and stopped after 100 epochs without improvement on a validation tenth. Its original inputs are statistics of sampled independent sets in a graph coloring master and have no routing counterpart, so it reads the same features as \texttt{SPARSE}. The label is the one the authors use: each training instance is solved ten times with a different solver seed and a different set of starting columns, every run certifying the same LP value, and the ten optimal duals are averaged, so that the target is an interior point of the optimal dual face. At run time the box is centered on the prediction, starts at width $1$, and is recomputed after every call from the ratio the authors derive, which assumes columns of unit cost. Below a width of $0.01$ the box is removed and the run finishes as standard CG.

\subsection{Network and training setup} \label{app:training-setup}

\begin{figure}
    \centering
    \includegraphics[width=0.85\linewidth]{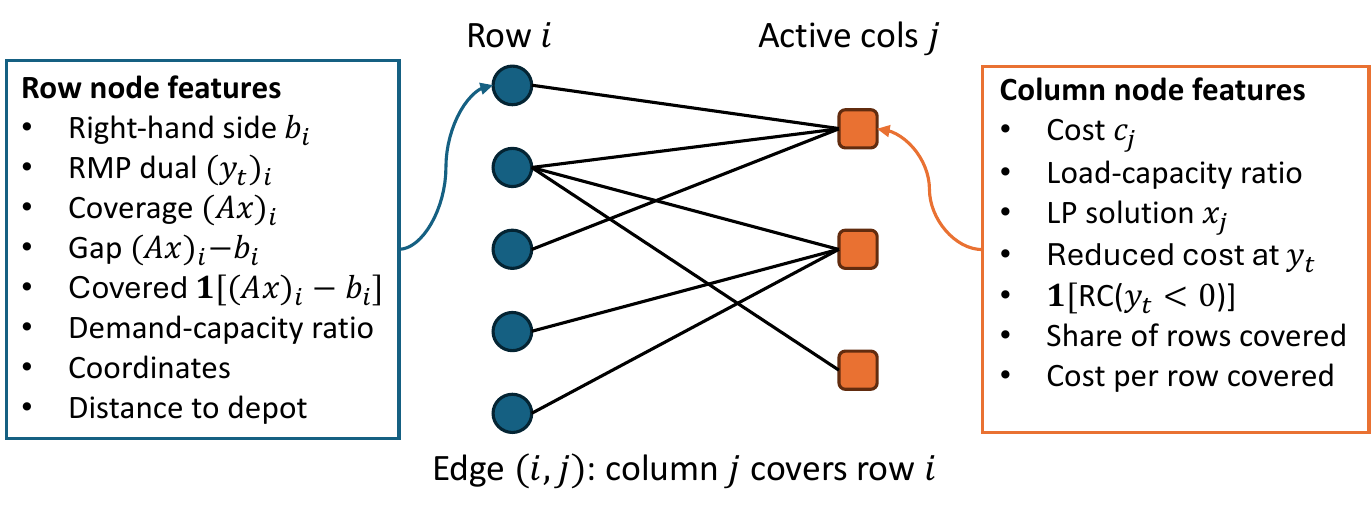}
    \caption{RMP state as a bipartite graph}
    \label{fig:state_graph}
\end{figure}

\paragraph{State.} The state is the RMP itself, encorded as a bipartite graph as shown in Figure~\ref{fig:state_graph}: one node per row, one node per active column that the current LP solution uses, and an edge wherever the column covers the row. Keeping only the active columns makes the graph's size independent of how long CG has been running. Lengths are divided by the average distance between two locations, so the features do not carry the instance's units. A row node holds nine features: its right-hand side, the anchor price, the coverage the current solution gives it, the difference between the two, an indicator that the row is exactly covered, the customer's demand over the vehicle capacity, its two coordinates rescaled to the unit square, and its distance to the depot. A column node holds eight: its cost, its load over the capacity, its value in the current solution, an indicator that this value is positive, its reduced cost at the anchor, an indicator that this reduced cost is negative, the share of rows it covers, and its cost per row covered. For cutting stock the rows are item types and the columns patterns, the geometric features are replaced by widths and demands, and each edge carries how many times the pattern cuts the item.

\texttt{SPARSE} and \texttt{ASCG} retain their original prediction settings and therefore use instance-level features instead of intermediate RMP states. To separate the effect of architecture from that of the learning objective, Figure~\ref{fig:theory}(A1) additionally evaluates SCDP with the baseline network: most of the improvement is retained, indicating that the principal gain arises from the self-consistent full-pool objective rather than the particular graph architecture.

\paragraph{Network.} Two small feed-forward networks embed the row and the column features into $64$ dimensions. Three rounds of message passing follow, each updating the columns from their rows and then the rows from their columns, with the messages summarized by their mean and their maximum and added to the previous embedding. A two-layer head reads one number per row. The network has about 113{,}000 weights for CVRP and CVRPTW, and about 163{,}000 for CSP, where the messages also include the edge counts.

\paragraph{Training.} We use Adam at step size $10^{-3}$, batches of eight states accumulated before each update, gradients clipped at $1$, at most 150 epochs, and early stopping after twelve epochs without improvement on a fifth of the instances held out for validation, with the best of those epochs kept. The gradient is with temperature $\tau=4$, $J=64$ perturbations, and pools of depth $L=50$ for CVRP and CVRPTW at $35$-node instances. For CSP, the temperature is a hundredth of the average dual and pools hold $200$ patterns. The proximal step size is set to the price scale, and we sweep $\eta \in\{0.5,1,2\}$ to find the candidate. A perturbation draws one uniform number in $[-1,1]$ for every primitive. Each training state costs one pricing call to build \ED\, replay pool used in the main experiment. All $J$ draws are then scored against that frozen pool, and then we update the gradient estimator according to Eq.~\eqref{eq:corrected-replay-gradient}. Validation reports the gain in the smoothed dual $D_{\tau}$ at the predicted price $q_{\theta}$, with the same perturbations used at both \CE\, and \HD\, prices. {We use the total column weight of an optimal root-node LP solution, computed once per training instance, as the weight bound in CVRP and CVRPTW.} For CSP, every pattern costs one roll, so $\sum_xw_x=\sum_xc_xw_x$ holds for every feasible solution, and every optimal solution has total weight exactly $P$.

{The choice of $U$ does not affect the theoretical properties of the framework, a valid $U$ is easy to obtain, and $U$ does not appear at deployment. The theory requires only property (a) of Appendix~\ref{app:normalization}: adding $\sum_xw_x\le U$ must leave the LP optimum $P$ unchanged. Every theoretical result holds for any such $U$, and any larger value is also valid, so $U$ is easy to obtain. Here, we provide three methods for obtaining a valid $U$:}

\begin{enumerate}
    \item {\textbf{Number of customers.} The routing master is set partitioning and every route covers at least one customer, so every feasible solution has $\sum_xw_x\le m$ (Appendix~\ref{app:normalization-examples}). This does not require any further computation.}
    \item {\textbf{A heuristic solution.} With positive route costs, the cost of any heuristic solution divided by the cheapest route cost bounds the total weight of every optimal LP solution (Appendix~\ref{app:normalization-examples}).}
    \item {\textbf{The LP solution.} The total weight of an optimal LP solution keeps that solution feasible, so $P$ is preserved.}
\end{enumerate}

{$U$ only scales the training gradient. At deployment, the network outputs $q_\theta$ and CG prices it with the ordinary pricing problem, so $U$ never enters. CG correctness does not depend on $U$ either, since termination is certified only by exact pricing at $y_t$.}

\subsection{Experimental Environment}
Experiments were conducted on a workstation equipped with an AMD Ryzen Threadripper PRO 7955WX v16 CPU and 1 NVIDIA RTX 5090 (32GB vRAM), running Ubuntu 22.04 LTS. The models were implemented using Python 3.10 and PyTorch 2.7.0, with additional libraries including torch-scatter 2.1.2, torch-geometric 2.6.1 and Guorbi 12.0.2. The master problems are solved by Gurobi and the routing pricers are those of RouteOpt~\citep{routeopt}.

\subsection{Additional Experiment Results}
\label{app:E_add}

\begin{table}[t]
\centering
\caption{Per-instance comparison of the two fastest methods at $K=1000$ on the CVRP X Set.}
\label{tab:top3-per-instance-k1000}
\small
\setlength{\tabcolsep}{2pt}
\resizebox{\linewidth}{!}{%
\begin{tabular}{l rrrr rrrr rrrr}
\toprule
 & \multicolumn{4}{c}{Standard CG} & \multicolumn{8}{c}{Change vs.\ standard CG} \\
\cmidrule(lr){2-5} \cmidrule(lr){6-13}
 & & & & & \multicolumn{4}{c}{\texttt{SCDP}} & \multicolumn{4}{c}{\texttt{SPARSE}} \\
\cmidrule(lr){6-9} \cmidrule(lr){10-13}
Instance & CG (s) & Iter. & RMP (s) & PP (s) & CG & Iter. & RMP & PP & CG & Iter. & RMP & PP \\
\midrule
X-n101-k25 & 1.12 & 23 & 0.16 & 0.58 & \textbf{\boldmath$-$67\%} & \textbf{\boldmath$-$57\%} & \textbf{\boldmath$-$84\%} & \textbf{\boldmath$-$58\%} & $-$46\% & $-$26\% & $-$69\% & $-$25\% \\
X-n106-k14 & 9.14 & 52 & 2.73 & 5.42 & \textbf{\boldmath$-$41\%} & \textbf{\boldmath$-$52\%} & \textbf{\boldmath$-$76\%} & \textbf{\boldmath$-$22\%} & $-$17\% & $-$33\% & $-$59\% & +8\% \\
X-n110-k13 & 6.60 & 55 & 2.61 & 2.82 & \textbf{\boldmath$-$63\%} & \textbf{\boldmath$-$64\%} & \textbf{\boldmath$-$95\%} & \textbf{\boldmath$-$28\%} & $-$55\% & $-$60\% & $-$91\% & $-$16\% \\
X-n115-k10 & 243.07 & 464 & 160.90 & 68.31 & \textbf{\boldmath$-$96\%} & \textbf{\boldmath$-$95\%} & \textbf{\boldmath$-$99\%} & \textbf{\boldmath$-$87\%} & $-$94\% & $-$91\% & $-$99\% & $-$81\% \\
X-n120-k6 & 87.32 & 184 & 61.52 & 21.71 & \textbf{\boldmath$-$82\%} & \textbf{\boldmath$-$70\%} & \textbf{\boldmath$-$95\%} & \textbf{\boldmath$-$48\%} & $-$56\% & $-$37\% & $-$73\% & $-$8\% \\
X-n125-k30 & 6.87 & 51 & 1.25 & 4.33 & \textbf{\boldmath$-$52\%} & \textbf{\boldmath$-$63\%} & \textbf{\boldmath$-$82\%} & \textbf{\boldmath$-$38\%} & $-$9\% & $-$24\% & $-$44\% & +10\% \\
X-n129-k18 & 10.49 & 78 & 4.76 & 4.07 & \textbf{\boldmath$-$64\%} & \textbf{\boldmath$-$67\%} & \textbf{\boldmath$-$92\%} & \textbf{\boldmath$-$28\%} & $-$42\% & $-$45\% & $-$71\% & $-$7\% \\
X-n139-k10 & 45.69 & 112 & 17.27 & 25.36 & \textbf{\boldmath$-$58\%} & \textbf{\boldmath$-$74\%} & \textbf{\boldmath$-$97\%} & \textbf{\boldmath$-$30\%} & $-$44\% & $-$51\% & $-$85\% & $-$14\% \\
X-n148-k46 & 1.11 & 26 & 0.22 & 0.47 & \textbf{\boldmath$-$55\%} & \textbf{\boldmath$-$50\%} & \textbf{\boldmath$-$87\%} & \textbf{\boldmath$-$21\%} & $-$44\% & $-$23\% & $-$70\% & $-$10\% \\
X-n153-k22 & 46.93 & 183 & 14.67 & 26.90 & \textbf{\boldmath$-$62\%} & \textbf{\boldmath$-$77\%} & \textbf{\boldmath$-$93\%} & \textbf{\boldmath$-$42\%} & $-$40\% & $-$45\% & $-$69\% & $-$22\% \\
X-n157-k13 & 18.61 & 105 & 11.97 & 4.36 & \textbf{\boldmath$-$54\%} & \textbf{\boldmath$-$35\%} & \textbf{\boldmath$-$75\%} & \textbf{\boldmath$-$12\%} & $-$31\% & $-$22\% & $-$43\% & +1\% \\
X-n162-k11 & 115.16 & 152 & 34.25 & 76.51 & \textbf{\boldmath$-$48\%} & \textbf{\boldmath$-$74\%} & \textbf{\boldmath$-$97\%} & \textbf{\boldmath$-$24\%} & $-$24\% & $-$47\% & $-$78\% & +2\% \\
X-n167-k10 & 186.95 & 196 & 85.72 & 95.84 & \textbf{\boldmath$-$46\%} & \textbf{\boldmath$-$53\%} & \textbf{\boldmath$-$89\%} & $-$6\% & $-$34\% & $-$44\% & $-$62\% & \textbf{\boldmath$-$8\%} \\
X-n172-k51 & 5.47 & 39 & 0.67 & 3.86 & \textbf{\boldmath$-$44\%} & \textbf{\boldmath$-$44\%} & \textbf{\boldmath$-$69\%} & \textbf{\boldmath$-$40\%} & $-$22\% & $-$23\% & $-$52\% & $-$8\% \\
X-n176-k26 & 62.06 & 157 & 25.68 & 31.69 & \textbf{\boldmath$-$75\%} & \textbf{\boldmath$-$80\%} & \textbf{\boldmath$-$97\%} & \textbf{\boldmath$-$56\%} & $-$17\% & $-$22\% & $-$46\% & +9\% \\
X-n181-k23 & 8.73 & 64 & 5.11 & 2.06 & \textbf{\boldmath$-$69\%} & \textbf{\boldmath$-$52\%} & \textbf{\boldmath$-$86\%} & \textbf{\boldmath$-$33\%} & $-$55\% & $-$41\% & $-$72\% & $-$13\% \\
X-n186-k15 & 99.80 & 136 & 30.12 & 65.68 & \textbf{\boldmath$-$23\%} & \textbf{\boldmath$-$49\%} & \textbf{\boldmath$-$85\%} & +7\% & \textbf{\boldmath$-$23\%} & \textbf{\boldmath$-$49\%} & $-$74\% & \textbf{\boldmath+3\%} \\
X-n190-k8 & 976.04 & 375 & 448.16 & 514.24 & \textbf{\boldmath$-$63\%} & \textbf{\boldmath$-$65\%} & \textbf{\boldmath$-$76\%} & \textbf{\boldmath$-$52\%} & $-$46\% & $-$51\% & $-$50\% & $-$40\% \\
X-n195-k51 & 4.95 & 40 & 0.70 & 3.35 & \textbf{\boldmath$-$58\%} & \textbf{\boldmath$-$60\%} & \textbf{\boldmath$-$91\%} & \textbf{\boldmath$-$46\%} & $-$30\% & $-$38\% & $-$81\% & $-$12\% \\
X-n200-k36 & 12.34 & 54 & 3.02 & 7.98 & \textbf{\boldmath$-$38\%} & \textbf{\boldmath$-$48\%} & \textbf{\boldmath$-$76\%} & \textbf{\boldmath$-$23\%} & $-$2\% & $-$17\% & $-$44\% & +18\% \\
\midrule
Total & 1948.44 & 2546 & 911.48 & 965.55 & \textbf{\boldmath$-$63\%} & \textbf{\boldmath$-$69\%} & \textbf{\boldmath$-$85\%} & \textbf{\boldmath$-$42\%} & $-$48\% & $-$49\% & $-$65\% & $-$28\% \\
Geo.\ mean & 23.01 & 91 & 7.51 & 10.88 & \textbf{\boldmath$-$58\%} & \textbf{\boldmath$-$61\%} & \textbf{\boldmath$-$87\%} & \textbf{\boldmath$-$34\%} & $-$37\% & $-$39\% & $-$67\% & $-$11\% \\
\bottomrule
\end{tabular}}
\end{table}

\begin{table}[t]
\centering
\caption{Per-instance comparison of the two fastest methods at $K=1000$ on the Solomon CVRPTW (Family C)}
\label{tab:top2-per-instance-solomon-k200-c}
\small
\setlength{\tabcolsep}{2pt}
\resizebox{\linewidth}{!}{%
\begin{tabular}{l rrrr rrrr rrrr}
\toprule
 & \multicolumn{4}{c}{Standard CG} & \multicolumn{8}{c}{Change vs.\ standard CG} \\
\cmidrule(lr){2-5} \cmidrule(lr){6-13}
 & & & & & \multicolumn{4}{c}{\texttt{SCDP}} & \multicolumn{4}{c}{\texttt{SPARSE}} \\
\cmidrule(lr){6-9} \cmidrule(lr){10-13}
Instance & CG (s) & Iter. & RMP (s) & PP (s) & CG & Iter. & RMP & PP & CG & Iter. & RMP & PP \\
\midrule
C101 & 0.63 & 55 & 0.25 & 0.22 & \textbf{\boldmath$-$74\%} & \textbf{\boldmath$-$71\%} & \textbf{\boldmath$-$96\%} & \textbf{\boldmath$-$68\%} & $-$66\% & $-$64\% & $-$94\% & $-$63\% \\
C102 & 1.53 & 80 & 0.72 & 0.59 & $-$67\% & $-$66\% & $-$95\% & $-$49\% & \textbf{\boldmath$-$83\%} & \textbf{\boldmath$-$76\%} & \textbf{\boldmath$-$97\%} & \textbf{\boldmath$-$67\%} \\
C103 & 4.54 & 121 & 1.50 & 2.49 & $-$74\% & $-$70\% & $-$95\% & $-$67\% & \textbf{\boldmath$-$81\%} & \textbf{\boldmath$-$77\%} & \textbf{\boldmath$-$96\%} & \textbf{\boldmath$-$71\%} \\
C104 & 7.54 & 102 & 1.80 & 5.22 & $-$53\% & $-$52\% & $-$92\% & $-$42\% & \textbf{\boldmath$-$67\%} & \textbf{\boldmath$-$67\%} & \textbf{\boldmath$-$95\%} & \textbf{\boldmath$-$57\%} \\
C105 & 0.77 & 54 & 0.36 & 0.24 & $-$63\% & \textbf{\boldmath$-$69\%} & \textbf{\boldmath$-$96\%} & $-$63\% & \textbf{\boldmath$-$83\%} & $-$67\% & $-$95\% & \textbf{\boldmath$-$69\%} \\
C106 & 1.15 & 74 & 0.51 & 0.41 & $-$73\% & $-$68\% & $-$96\% & $-$63\% & \textbf{\boldmath$-$90\%} & \textbf{\boldmath$-$80\%} & \textbf{\boldmath$-$99\%} & \textbf{\boldmath$-$81\%} \\
C107 & 0.73 & 57 & 0.35 & 0.24 & $-$59\% & $-$60\% & \textbf{\boldmath$-$94\%} & $-$39\% & \textbf{\boldmath$-$75\%} & \textbf{\boldmath$-$68\%} & \textbf{\boldmath$-$94\%} & \textbf{\boldmath$-$56\%} \\
C108 & 1.46 & 75 & 0.60 & 0.59 & $-$69\% & $-$61\% & $-$95\% & $-$55\% & \textbf{\boldmath$-$88\%} & \textbf{\boldmath$-$81\%} & \textbf{\boldmath$-$98\%} & \textbf{\boldmath$-$78\%} \\
C109 & 3.68 & 113 & 1.49 & 1.68 & $-$72\% & $-$65\% & $-$96\% & $-$56\% & \textbf{\boldmath$-$86\%} & \textbf{\boldmath$-$79\%} & \textbf{\boldmath$-$98\%} & \textbf{\boldmath$-$76\%} \\
C201 & 12.32 & 256 & 9.72 & 1.61 & \textbf{\boldmath$-$81\%} & \textbf{\boldmath$-$63\%} & \textbf{\boldmath$-$94\%} & \textbf{\boldmath$-$54\%} & $-$79\% & $-$50\% & $-$87\% & $-$51\% \\
C202 & 72.04 & 772 & 58.75 & 11.07 & \textbf{\boldmath$-$95\%} & \textbf{\boldmath$-$87\%} & \textbf{\boldmath$-$98\%} & \textbf{\boldmath$-$82\%} & $-$87\% & $-$68\% & $-$93\% & $-$61\% \\
C203 & 98.01 & 541 & 72.66 & 22.81 & \textbf{\boldmath$-$91\%} & \textbf{\boldmath$-$74\%} & \textbf{\boldmath$-$98\%} & \textbf{\boldmath$-$75\%} & $-$89\% & $-$68\% & $-$96\% & $-$69\% \\
C204 & 390.19 & 835 & 278.76 & 106.26 & \textbf{\boldmath$-$95\%} & \textbf{\boldmath$-$87\%} & \textbf{\boldmath$-$99\%} & $-$84\% & \textbf{\boldmath$-$95\%} & $-$86\% & \textbf{\boldmath$-$99\%} & \textbf{\boldmath$-$86\%} \\
C205 & 112.46 & 759 & 102.61 & 6.19 & \textbf{\boldmath$-$98\%} & \textbf{\boldmath$-$91\%} & \textbf{\boldmath$-$99.6\%} & \textbf{\boldmath$-$88\%} & $-$97\% & $-$79\% & $-$98\% & $-$72\% \\
C206 & 223.52 & 986 & 204.75 & 13.75 & \textbf{\boldmath$-$99\%} & \textbf{\boldmath$-$92\%} & \textbf{\boldmath$-$99.7\%} & \textbf{\boldmath$-$90\%} & $-$97\% & $-$76\% & $-$98\% & $-$79\% \\
C207 & 216.44 & 947 & 188.38 & 23.44 & \textbf{\boldmath$-$98\%} & \textbf{\boldmath$-$92\%} & \textbf{\boldmath$-$99.7\%} & \textbf{\boldmath$-$90\%} & $-$97\% & $-$78\% & $-$99\% & $-$81\% \\
C208 & 1126.19 & 2168 & 1057.95 & 56.16 & \textbf{\boldmath$-$99.8\%} & \textbf{\boldmath$-$97\%} & \textbf{\boldmath$-$99.96\%} & \textbf{\boldmath$-$97\%} & $-$99.6\% & $-$95\% & $-$99.9\% & $-$95\% \\
C1\_2\_1 & 0.29 & 35 & 0.10 & 0.10 & $-$2\% & \textbf{\boldmath$-$26\%} & \textbf{\boldmath$-$58\%} & $-$17\% & \textbf{\boldmath$-$31\%} & $-$23\% & $-$48\% & \textbf{\boldmath$-$20\%} \\
C1\_2\_2 & 0.80 & 58 & 0.27 & 0.41 & $-$2\% & \textbf{\boldmath$-$29\%} & \textbf{\boldmath$-$55\%} & \textbf{\boldmath$-$11\%} & \textbf{\boldmath$-$18\%} & $-$14\% & $-$50\% & +3\% \\
C1\_2\_3 & 2.31 & 64 & 0.65 & 1.44 & $-$16\% & \textbf{\boldmath$-$22\%} & \textbf{\boldmath$-$66\%} & \textbf{\boldmath$-$7\%} & \textbf{\boldmath$-$23\%} & $-$16\% & $-$63\% & $-$2\% \\
C1\_2\_4 & 6.35 & 87 & 1.09 & 4.86 & $-$29\% & $-$44\% & $-$75\% & $-$24\% & \textbf{\boldmath$-$41\%} & \textbf{\boldmath$-$47\%} & \textbf{\boldmath$-$79\%} & \textbf{\boldmath$-$33\%} \\
C1\_2\_5 & 0.42 & 36 & 0.19 & 0.13 & $-$22\% & \textbf{\boldmath$-$28\%} & \textbf{\boldmath$-$69\%} & $-$14\% & \textbf{\boldmath$-$39\%} & $-$22\% & $-$59\% & \textbf{\boldmath$-$18\%} \\
C1\_2\_6 & 0.50 & 39 & 0.20 & 0.19 & $-$1\% & \textbf{\boldmath$-$18\%} & \textbf{\boldmath$-$60\%} & +5\% & \textbf{\boldmath$-$33\%} & $-$15\% & $-$51\% & \textbf{\boldmath$-$18\%} \\
C1\_2\_7 & 0.66 & 41 & 0.29 & 0.25 & +4\% & $-$20\% & $-$60\% & +33\% & \textbf{\boldmath$-$45\%} & \textbf{\boldmath$-$24\%} & \textbf{\boldmath$-$65\%} & \textbf{\boldmath$-$24\%} \\
C1\_2\_8 & 0.97 & 45 & 0.40 & 0.40 & $-$30\% & \textbf{\boldmath$-$33\%} & \textbf{\boldmath$-$78\%} & \textbf{\boldmath$-$29\%} & \textbf{\boldmath$-$42\%} & $-$29\% & $-$68\% & $-$26\% \\
C1\_2\_9 & 1.93 & 59 & 0.59 & 1.01 & \textbf{\boldmath$-$47\%} & $-$32\% & \textbf{\boldmath$-$81\%} & \textbf{\boldmath$-$47\%} & $-$41\% & \textbf{\boldmath$-$37\%} & $-$67\% & $-$20\% \\
C1\_2\_10 & 2.83 & 63 & 0.74 & 1.85 & $-$29\% & \textbf{\boldmath$-$30\%} & \textbf{\boldmath$-$75\%} & $-$21\% & \textbf{\boldmath$-$44\%} & $-$25\% & $-$73\% & \textbf{\boldmath$-$37\%} \\
C2\_2\_1 & 4.85 & 160 & 3.44 & 0.84 & \textbf{\boldmath$-$86\%} & \textbf{\boldmath$-$75\%} & \textbf{\boldmath$-$95\%} & \textbf{\boldmath$-$77\%} & $-$84\% & $-$67\% & $-$90\% & $-$72\% \\
C2\_2\_2 & 16.48 & 257 & 12.00 & 3.28 & $-$87\% & \textbf{\boldmath$-$76\%} & \textbf{\boldmath$-$95\%} & $-$73\% & \textbf{\boldmath$-$89\%} & $-$67\% & $-$94\% & \textbf{\boldmath$-$75\%} \\
C2\_2\_3 & 22.92 & 235 & 13.60 & 8.17 & \textbf{\boldmath$-$79\%} & \textbf{\boldmath$-$68\%} & \textbf{\boldmath$-$92\%} & \textbf{\boldmath$-$64\%} & $-$73\% & $-$51\% & $-$88\% & $-$51\% \\
C2\_2\_4 & 77.91 & 341 & 37.16 & 38.76 & $-$76\% & \textbf{\boldmath$-$67\%} & \textbf{\boldmath$-$94\%} & $-$62\% & \textbf{\boldmath$-$78\%} & \textbf{\boldmath$-$67\%} & $-$93\% & \textbf{\boldmath$-$63\%} \\
C2\_2\_5 & 13.98 & 242 & 10.86 & 2.05 & \textbf{\boldmath$-$92\%} & \textbf{\boldmath$-$80\%} & \textbf{\boldmath$-$98\%} & \textbf{\boldmath$-$83\%} & \textbf{\boldmath$-$92\%} & $-$79\% & $-$97\% & $-$80\% \\
C2\_2\_6 & 19.96 & 264 & 15.74 & 2.74 & $-$90\% & $-$75\% & $-$96\% & $-$75\% & \textbf{\boldmath$-$94\%} & \textbf{\boldmath$-$78\%} & \textbf{\boldmath$-$98\%} & \textbf{\boldmath$-$78\%} \\
C2\_2\_7 & 38.70 & 383 & 31.79 & 5.13 & $-$95\% & \textbf{\boldmath$-$84\%} & $-$98\% & \textbf{\boldmath$-$84\%} & \textbf{\boldmath$-$96\%} & $-$81\% & \textbf{\boldmath$-$99\%} & $-$83\% \\
C2\_2\_8 & 46.87 & 371 & 39.12 & 5.79 & $-$94\% & \textbf{\boldmath$-$84\%} & \textbf{\boldmath$-$98\%} & \textbf{\boldmath$-$83\%} & \textbf{\boldmath$-$95\%} & \textbf{\boldmath$-$84\%} & \textbf{\boldmath$-$98\%} & $-$80\% \\
C2\_2\_9 & 85.33 & 455 & 71.23 & 11.46 & $-$95\% & $-$80\% & \textbf{\boldmath$-$99\%} & $-$81\% & \textbf{\boldmath$-$97\%} & \textbf{\boldmath$-$85\%} & \textbf{\boldmath$-$99\%} & \textbf{\boldmath$-$88\%} \\
C2\_2\_10 & 50.31 & 322 & 38.40 & 10.14 & $-$91\% & \textbf{\boldmath$-$76\%} & \textbf{\boldmath$-$97\%} & \textbf{\boldmath$-$78\%} & \textbf{\boldmath$-$92\%} & \textbf{\boldmath$-$76\%} & \textbf{\boldmath$-$97\%} & $-$77\% \\
\midrule
Total & 2667.58 & 11552 & 2259.04 & 351.94 & \textbf{\boldmath$-$96\%} & \textbf{\boldmath$-$82\%} & \textbf{\boldmath$-$99\%} & \textbf{\boldmath$-$80\%} & \textbf{\boldmath$-$96\%} & $-$77\% & \textbf{\boldmath$-$99\%} & $-$78\% \\
Geo.\ mean & 8.44 & 163 & 4.40 & 2.19 & $-$82\% & \textbf{\boldmath$-$70\%} & \textbf{\boldmath$-$95\%} & \textbf{\boldmath$-$66\%} & \textbf{\boldmath$-$85\%} & $-$67\% & $-$94\% & \textbf{\boldmath$-$66\%} \\
\bottomrule
\end{tabular}}
\end{table}

\begin{table}[t]
\centering
\caption{Per-instance comparison of the two fastest methods at $K=1000$ on the Solomon CVRPTW (Family R)}
\label{tab:top2-per-instance-solomon-k200-r}
\small
\setlength{\tabcolsep}{2pt}
\resizebox{\linewidth}{!}{%
\begin{tabular}{l rrrr rrrr rrrr}
\toprule
 & \multicolumn{4}{c}{Standard CG} & \multicolumn{8}{c}{Change vs.\ standard CG} \\
\cmidrule(lr){2-5} \cmidrule(lr){6-13}
 & & & & & \multicolumn{4}{c}{\texttt{SCDP}} & \multicolumn{4}{c}{\texttt{SPARSE}} \\
\cmidrule(lr){6-9} \cmidrule(lr){10-13}
Instance & CG (s) & Iter. & RMP (s) & PP (s) & CG & Iter. & RMP & PP & CG & Iter. & RMP & PP \\
\midrule
R101 & 0.19 & 23 & 0.07 & 0.05 & +43\% & \textbf{\boldmath$-$4\%} & \textbf{\boldmath$-$37\%} & +75\% & \textbf{\boldmath$-$1\%} & \textbf{\boldmath$-$4\%} & $-$27\% & \textbf{\boldmath+31\%} \\
R102 & 0.59 & 37 & 0.14 & 0.37 & $-$1\% & \textbf{\boldmath$-$5\%} & \textbf{\boldmath$-$18\%} & \textbf{\boldmath$-$35\%} & \textbf{\boldmath$-$16\%} & \textbf{\boldmath$-$5\%} & $-$8\% & $-$24\% \\
R103 & 1.28 & 42 & 0.34 & 0.80 & +36\% & +14\% & \textbf{\boldmath$-$11\%} & +31\% & \textbf{\boldmath$-$2\%} & \textbf{\boldmath+2\%} & +8\% & \textbf{\boldmath$-$11\%} \\
R104 & 3.37 & 45 & 0.71 & 2.30 & +2\% & +2\% & $-$44\% & +14\% & \textbf{\boldmath$-$18\%} & \textbf{\boldmath$-$4\%} & \textbf{\boldmath$-$52\%} & \textbf{\boldmath0\%} \\
R105 & 0.44 & 27 & 0.18 & 0.15 & +48\% & +7\% & +1\% & +24\% & \textbf{\boldmath0\%} & \textbf{\boldmath0\%} & \textbf{\boldmath$-$6\%} & \textbf{\boldmath+10\%} \\
R106 & 1.01 & 37 & 0.37 & 0.48 & \textbf{\boldmath$-$6\%} & \textbf{\boldmath0\%} & \textbf{\boldmath$-$44\%} & \textbf{\boldmath$-$4\%} & +26\% & +22\% & $-$28\% & +86\% \\
R107 & 1.81 & 42 & 0.55 & 1.11 & +30\% & +10\% & $-$34\% & +24\% & \textbf{\boldmath$-$8\%} & \textbf{\boldmath+2\%} & \textbf{\boldmath$-$45\%} & \textbf{\boldmath+13\%} \\
R108 & 3.58 & 46 & 0.73 & 2.55 & \textbf{\boldmath0\%} & \textbf{\boldmath$-$7\%} & \textbf{\boldmath$-$45\%} & \textbf{\boldmath+2\%} & \textbf{\boldmath0\%} & +4\% & $-$42\% & +18\% \\
R109 & 0.80 & 31 & 0.25 & 0.30 & +6\% & +26\% & \textbf{\boldmath$-$30\%} & +33\% & \textbf{\boldmath$-$15\%} & \textbf{\boldmath+23\%} & $-$24\% & \textbf{\boldmath+29\%} \\
R110 & 1.72 & 38 & 0.50 & 1.04 & +2\% & \textbf{\boldmath$-$11\%} & $-$54\% & +16\% & \textbf{\boldmath$-$31\%} & $-$5\% & \textbf{\boldmath$-$57\%} & \textbf{\boldmath$-$16\%} \\
R111 & 1.64 & 42 & 0.45 & 1.07 & $-$10\% & $-$10\% & $-$44\% & $-$11\% & \textbf{\boldmath$-$26\%} & \textbf{\boldmath$-$14\%} & \textbf{\boldmath$-$50\%} & \textbf{\boldmath$-$17\%} \\
R112 & 3.36 & 49 & 0.79 & 2.36 & $-$17\% & $-$27\% & $-$69\% & \textbf{\boldmath$-$6\%} & \textbf{\boldmath$-$21\%} & \textbf{\boldmath$-$31\%} & \textbf{\boldmath$-$70\%} & $-$1\% \\
R201 & 13.51 & 177 & 10.91 & 1.86 & \textbf{\boldmath$-$74\%} & \textbf{\boldmath$-$50\%} & \textbf{\boldmath$-$83\%} & \textbf{\boldmath$-$58\%} & $-$73\% & $-$41\% & $-$79\% & $-$55\% \\
R202 & 21.91 & 208 & 15.24 & 5.51 & \textbf{\boldmath$-$66\%} & \textbf{\boldmath$-$50\%} & \textbf{\boldmath$-$80\%} & \textbf{\boldmath$-$47\%} & $-$62\% & $-$41\% & $-$72\% & $-$39\% \\
R203 & 52.55 & 255 & 29.37 & 21.50 & \textbf{\boldmath$-$69\%} & \textbf{\boldmath$-$55\%} & \textbf{\boldmath$-$82\%} & \textbf{\boldmath$-$59\%} & $-$62\% & $-$49\% & $-$77\% & $-$42\% \\
R204 & 147.64 & 333 & 73.63 & 71.48 & $-$76\% & $-$65\% & $-$92\% & $-$63\% & \textbf{\boldmath$-$80\%} & \textbf{\boldmath$-$66\%} & \textbf{\boldmath$-$93\%} & \textbf{\boldmath$-$66\%} \\
R205 & 34.48 & 219 & 25.04 & 7.77 & \textbf{\boldmath$-$80\%} & \textbf{\boldmath$-$55\%} & \textbf{\boldmath$-$89\%} & \textbf{\boldmath$-$62\%} & $-$75\% & $-$43\% & $-$83\% & $-$51\% \\
R206 & 64.48 & 264 & 40.04 & 22.67 & \textbf{\boldmath$-$78\%} & \textbf{\boldmath$-$55\%} & \textbf{\boldmath$-$89\%} & \textbf{\boldmath$-$65\%} & $-$73\% & $-$48\% & $-$84\% & $-$56\% \\
R207 & 95.67 & 267 & 49.43 & 44.08 & \textbf{\boldmath$-$68\%} & \textbf{\boldmath$-$52\%} & \textbf{\boldmath$-$82\%} & \textbf{\boldmath$-$56\%} & $-$67\% & $-$45\% & \textbf{\boldmath$-$82\%} & $-$51\% \\
R208 & 165.97 & 326 & 66.98 & 96.64 & \textbf{\boldmath$-$73\%} & \textbf{\boldmath$-$63\%} & \textbf{\boldmath$-$92\%} & \textbf{\boldmath$-$61\%} & $-$71\% & \textbf{\boldmath$-$63\%} & \textbf{\boldmath$-$92\%} & $-$57\% \\
R209 & 38.31 & 236 & 24.85 & 12.09 & \textbf{\boldmath$-$78\%} & \textbf{\boldmath$-$59\%} & \textbf{\boldmath$-$89\%} & \textbf{\boldmath$-$64\%} & $-$75\% & $-$52\% & $-$86\% & $-$52\% \\
R210 & 40.37 & 209 & 23.90 & 14.95 & \textbf{\boldmath$-$70\%} & \textbf{\boldmath$-$51\%} & \textbf{\boldmath$-$84\%} & \textbf{\boldmath$-$56\%} & $-$66\% & $-$45\% & $-$81\% & $-$43\% \\
R211 & 144.84 & 366 & 75.47 & 66.64 & \textbf{\boldmath$-$88\%} & \textbf{\boldmath$-$77\%} & \textbf{\boldmath$-$96\%} & \textbf{\boldmath$-$82\%} & $-$84\% & $-$67\% & $-$95\% & $-$72\% \\
R1\_2\_1 & 0.49 & 37 & 0.25 & 0.12 & +15\% & \textbf{\boldmath$-$16\%} & \textbf{\boldmath$-$31\%} & \textbf{\boldmath$-$5\%} & \textbf{\boldmath$-$19\%} & +16\% & \textbf{\boldmath$-$31\%} & +12\% \\
R1\_2\_2 & 1.06 & 59 & 0.55 & 0.35 & +11\% & \textbf{\boldmath$-$27\%} & $-$38\% & +9\% & \textbf{\boldmath$-$25\%} & $-$22\% & \textbf{\boldmath$-$43\%} & \textbf{\boldmath+1\%} \\
R1\_2\_3 & 3.98 & 84 & 1.55 & 1.96 & $-$29\% & $-$27\% & $-$55\% & $-$24\% & \textbf{\boldmath$-$46\%} & \textbf{\boldmath$-$30\%} & \textbf{\boldmath$-$64\%} & \textbf{\boldmath$-$28\%} \\
R1\_2\_4 & 12.94 & 100 & 3.91 & 8.39 & $-$10\% & \textbf{\boldmath$-$24\%} & $-$47\% & \textbf{\boldmath+1\%} & \textbf{\boldmath$-$17\%} & $-$18\% & \textbf{\boldmath$-$55\%} & \textbf{\boldmath+1\%} \\
R1\_2\_5 & 1.12 & 46 & 0.59 & 0.37 & +13\% & +26\% & $-$20\% & \textbf{\boldmath$-$28\%} & \textbf{\boldmath$-$22\%} & \textbf{\boldmath+13\%} & \textbf{\boldmath$-$44\%} & $-$24\% \\
R1\_2\_6 & 2.25 & 70 & 0.96 & 0.92 & $-$42\% & \textbf{\boldmath$-$40\%} & \textbf{\boldmath$-$64\%} & \textbf{\boldmath$-$50\%} & \textbf{\boldmath$-$46\%} & $-$20\% & $-$51\% & $-$37\% \\
R1\_2\_7 & 4.51 & 90 & 1.78 & 2.32 & $-$14\% & $-$22\% & $-$35\% & $-$18\% & \textbf{\boldmath$-$38\%} & \textbf{\boldmath$-$40\%} & \textbf{\boldmath$-$49\%} & \textbf{\boldmath$-$30\%} \\
R1\_2\_8 & 15.59 & 104 & 4.62 & 10.32 & $-$29\% & $-$26\% & $-$62\% & $-$19\% & \textbf{\boldmath$-$41\%} & \textbf{\boldmath$-$32\%} & \textbf{\boldmath$-$73\%} & \textbf{\boldmath$-$26\%} \\
R1\_2\_9 & 1.57 & 61 & 0.84 & 0.40 & $-$25\% & $-$13\% & $-$46\% & \textbf{\boldmath$-$24\%} & \textbf{\boldmath$-$28\%} & \textbf{\boldmath$-$16\%} & \textbf{\boldmath$-$48\%} & +38\% \\
R1\_2\_10 & 3.66 & 88 & 1.96 & 1.40 & $-$48\% & \textbf{\boldmath$-$42\%} & \textbf{\boldmath$-$71\%} & \textbf{\boldmath$-$43\%} & \textbf{\boldmath$-$50\%} & $-$35\% & $-$70\% & $-$35\% \\
R2\_2\_1 & 18.61 & 232 & 15.99 & 1.69 & \textbf{\boldmath$-$88\%} & \textbf{\boldmath$-$71\%} & \textbf{\boldmath$-$93\%} & \textbf{\boldmath$-$78\%} & $-$87\% & $-$63\% & $-$91\% & $-$70\% \\
R2\_2\_2 & 34.31 & 306 & 28.26 & 4.52 & $-$79\% & \textbf{\boldmath$-$61\%} & \textbf{\boldmath$-$88\%} & \textbf{\boldmath$-$65\%} & \textbf{\boldmath$-$81\%} & $-$59\% & $-$86\% & $-$56\% \\
R2\_2\_3 & 151.58 & 643 & 124.10 & 24.26 & \textbf{\boldmath$-$88\%} & \textbf{\boldmath$-$74\%} & \textbf{\boldmath$-$94\%} & \textbf{\boldmath$-$66\%} & \textbf{\boldmath$-$88\%} & $-$70\% & \textbf{\boldmath$-$94\%} & $-$59\% \\
R2\_2\_4 & 1849.70 & 1683 & 1549.48 & 286.63 & \textbf{\boldmath$-$98\%} & \textbf{\boldmath$-$88\%} & \textbf{\boldmath$-$99\%} & \textbf{\boldmath$-$90\%} & $-$96\% & $-$86\% & \textbf{\boldmath$-$99\%} & $-$83\% \\
R2\_2\_5 & 73.94 & 361 & 67.28 & 4.28 & $-$93\% & $-$72\% & \textbf{\boldmath$-$96\%} & \textbf{\boldmath$-$77\%} & \textbf{\boldmath$-$94\%} & \textbf{\boldmath$-$73\%} & \textbf{\boldmath$-$96\%} & $-$74\% \\
R2\_2\_6 & 84.23 & 364 & 71.28 & 10.71 & $-$85\% & $-$58\% & \textbf{\boldmath$-$91\%} & \textbf{\boldmath$-$64\%} & \textbf{\boldmath$-$87\%} & \textbf{\boldmath$-$60\%} & \textbf{\boldmath$-$91\%} & $-$61\% \\
R2\_2\_7 & 192.13 & 502 & 146.30 & 42.69 & \textbf{\boldmath$-$87\%} & \textbf{\boldmath$-$63\%} & \textbf{\boldmath$-$95\%} & \textbf{\boldmath$-$67\%} & $-$84\% & $-$62\% & $-$92\% & $-$59\% \\
R2\_2\_8 & 5031.73 & 2885 & 4341.64 & 668.90 & \textbf{\boldmath$-$99\%} & \textbf{\boldmath$-$94\%} & \textbf{\boldmath$-$99.9\%} & \textbf{\boldmath$-$96\%} & \textbf{\boldmath$-$99\%} & \textbf{\boldmath$-$94\%} & $-$99.7\% & $-$94\% \\
R2\_2\_9 & 170.50 & 524 & 157.60 & 9.71 & \textbf{\boldmath$-$95\%} & \textbf{\boldmath$-$77\%} & \textbf{\boldmath$-$98\%} & \textbf{\boldmath$-$78\%} & \textbf{\boldmath$-$95\%} & $-$64\% & $-$97\% & $-$73\% \\
R2\_2\_10 & 258.07 & 622 & 234.14 & 19.88 & \textbf{\boldmath$-$96\%} & \textbf{\boldmath$-$77\%} & \textbf{\boldmath$-$98\%} & \textbf{\boldmath$-$84\%} & \textbf{\boldmath$-$96\%} & $-$71\% & \textbf{\boldmath$-$98\%} & $-$83\% \\
\midrule
Total & 8751.50 & 12180 & 7193.03 & 1477.60 & \textbf{\boldmath$-$95\%} & \textbf{\boldmath$-$70\%} & \textbf{\boldmath$-$98\%} & \textbf{\boldmath$-$83\%} & \textbf{\boldmath$-$95\%} & $-$67\% & \textbf{\boldmath$-$98\%} & $-$78\% \\
Geo.\ mean & 12.65 & 134 & 6.16 & 3.92 & $-$64\% & \textbf{\boldmath$-$47\%} & \textbf{\boldmath$-$81\%} & \textbf{\boldmath$-$48\%} & \textbf{\boldmath$-$66\%} & $-$42\% & $-$79\% & $-$42\% \\
\bottomrule
\end{tabular}}
\end{table}

\begin{table}[t]
\centering
\caption{Per-instance comparison of the two fastest methods at $K=1000$ on the Solomon CVRPTW (Family RC)}
\label{tab:top2-per-instance-solomon-k200-rc}
\small
\setlength{\tabcolsep}{2pt}
\resizebox{\linewidth}{!}{%
\begin{tabular}{l rrrr rrrr rrrr}
\toprule
 & \multicolumn{4}{c}{Standard CG} & \multicolumn{8}{c}{Change vs.\ standard CG} \\
\cmidrule(lr){2-5} \cmidrule(lr){6-13}
 & & & & & \multicolumn{4}{c}{\texttt{SCDP}} & \multicolumn{4}{c}{\texttt{SPARSE}} \\
\cmidrule(lr){6-9} \cmidrule(lr){10-13}
Instance & CG (s) & Iter. & RMP (s) & PP (s) & CG & Iter. & RMP & PP & CG & Iter. & RMP & PP \\
\midrule
RC101 & 0.32 & 26 & 0.12 & 0.12 & $-$3\% & $-$12\% & \textbf{\boldmath$-$58\%} & +5\% & \textbf{\boldmath$-$44\%} & \textbf{\boldmath$-$15\%} & $-$56\% & \textbf{\boldmath$-$33\%} \\
RC102 & 0.94 & 33 & 0.33 & 0.43 & +2\% & +15\% & \textbf{\boldmath$-$63\%} & +36\% & \textbf{\boldmath$-$32\%} & \textbf{\boldmath$-$9\%} & $-$48\% & \textbf{\boldmath$-$22\%} \\
RC103 & 1.40 & 37 & 0.34 & 0.72 & $-$19\% & +3\% & $-$54\% & +6\% & \textbf{\boldmath$-$33\%} & \textbf{\boldmath$-$5\%} & \textbf{\boldmath$-$60\%} & \textbf{\boldmath+1\%} \\
RC104 & 4.15 & 52 & 0.77 & 2.96 & \textbf{\boldmath$-$19\%} & \textbf{\boldmath$-$29\%} & \textbf{\boldmath$-$69\%} & \textbf{\boldmath$-$5\%} & $-$17\% & $-$13\% & $-$53\% & $-$1\% \\
RC105 & 0.64 & 27 & 0.14 & 0.23 & $-$3\% & +11\% & $-$13\% & +18\% & \textbf{\boldmath$-$47\%} & \textbf{\boldmath+7\%} & \textbf{\boldmath$-$37\%} & \textbf{\boldmath$-$14\%} \\
RC106 & 0.68 & 31 & 0.22 & 0.35 & +48\% & +6\% & \textbf{\boldmath$-$44\%} & +43\% & \textbf{\boldmath+5\%} & \textbf{\boldmath$-$10\%} & $-$10\% & \textbf{\boldmath+8\%} \\
RC107 & 1.72 & 37 & 0.57 & 0.95 & $-$32\% & \textbf{\boldmath$-$16\%} & \textbf{\boldmath$-$73\%} & \textbf{\boldmath$-$37\%} & \textbf{\boldmath$-$47\%} & \textbf{\boldmath$-$16\%} & \textbf{\boldmath$-$73\%} & $-$31\% \\
RC108 & 2.55 & 40 & 0.46 & 1.91 & +2\% & \textbf{\boldmath$-$12\%} & \textbf{\boldmath$-$65\%} & \textbf{\boldmath+12\%} & \textbf{\boldmath$-$3\%} & $-$7\% & $-$62\% & +14\% \\
RC201 & 8.62 & 129 & 5.75 & 1.89 & $-$71\% & \textbf{\boldmath$-$56\%} & \textbf{\boldmath$-$86\%} & $-$46\% & \textbf{\boldmath$-$74\%} & $-$55\% & $-$81\% & \textbf{\boldmath$-$55\%} \\
RC202 & 13.81 & 185 & 9.34 & 3.55 & \textbf{\boldmath$-$66\%} & \textbf{\boldmath$-$54\%} & \textbf{\boldmath$-$83\%} & \textbf{\boldmath$-$43\%} & $-$63\% & $-$50\% & $-$78\% & $-$28\% \\
RC203 & 73.27 & 273 & 44.52 & 26.77 & \textbf{\boldmath$-$78\%} & \textbf{\boldmath$-$62\%} & \textbf{\boldmath$-$92\%} & \textbf{\boldmath$-$61\%} & \textbf{\boldmath$-$78\%} & $-$55\% & $-$91\% & $-$56\% \\
RC204 & 206.43 & 559 & 107.53 & 95.57 & $-$82\% & \textbf{\boldmath$-$84\%} & \textbf{\boldmath$-$98\%} & $-$65\% & \textbf{\boldmath$-$86\%} & $-$82\% & \textbf{\boldmath$-$98\%} & \textbf{\boldmath$-$73\%} \\
RC205 & 14.63 & 188 & 9.60 & 4.05 & $-$64\% & $-$48\% & $-$82\% & $-$45\% & \textbf{\boldmath$-$74\%} & \textbf{\boldmath$-$52\%} & \textbf{\boldmath$-$85\%} & \textbf{\boldmath$-$56\%} \\
RC206 & 23.12 & 200 & 15.00 & 6.89 & $-$77\% & \textbf{\boldmath$-$62\%} & \textbf{\boldmath$-$91\%} & $-$61\% & \textbf{\boldmath$-$79\%} & $-$54\% & $-$87\% & \textbf{\boldmath$-$65\%} \\
RC207 & 18.04 & 171 & 9.75 & 7.53 & \textbf{\boldmath$-$65\%} & \textbf{\boldmath$-$50\%} & \textbf{\boldmath$-$83\%} & \textbf{\boldmath$-$51\%} & $-$64\% & $-$42\% & $-$80\% & $-$46\% \\
RC208 & 258.97 & 558 & 156.96 & 98.49 & \textbf{\boldmath$-$91\%} & \textbf{\boldmath$-$85\%} & \textbf{\boldmath$-$99\%} & \textbf{\boldmath$-$81\%} & \textbf{\boldmath$-$91\%} & $-$81\% & \textbf{\boldmath$-$99\%} & $-$79\% \\
RC1\_2\_1 & 0.75 & 47 & 0.37 & 0.21 & +13\% & $-$13\% & \textbf{\boldmath$-$53\%} & +53\% & \textbf{\boldmath$-$34\%} & \textbf{\boldmath$-$17\%} & $-$52\% & \textbf{\boldmath+9\%} \\
RC1\_2\_2 & 1.71 & 56 & 0.71 & 0.79 & $-$17\% & \textbf{\boldmath$-$12\%} & $-$59\% & $-$13\% & \textbf{\boldmath$-$43\%} & $-$11\% & \textbf{\boldmath$-$61\%} & \textbf{\boldmath$-$28\%} \\
RC1\_2\_3 & 4.66 & 83 & 1.90 & 2.37 & $-$15\% & \textbf{\boldmath$-$20\%} & \textbf{\boldmath$-$59\%} & +7\% & \textbf{\boldmath$-$29\%} & $-$12\% & \textbf{\boldmath$-$59\%} & \textbf{\boldmath0\%} \\
RC1\_2\_4 & 14.43 & 123 & 4.38 & 9.36 & $-$29\% & $-$39\% & \textbf{\boldmath$-$70\%} & $-$15\% & \textbf{\boldmath$-$44\%} & \textbf{\boldmath$-$46\%} & \textbf{\boldmath$-$70\%} & \textbf{\boldmath$-$31\%} \\
RC1\_2\_5 & 2.12 & 62 & 0.86 & 0.87 & \textbf{\boldmath$-$51\%} & \textbf{\boldmath$-$27\%} & \textbf{\boldmath$-$72\%} & \textbf{\boldmath$-$44\%} & $-$3\% & $-$6\% & $-$38\% & +56\% \\
RC1\_2\_6 & 1.48 & 52 & 0.66 & 0.63 & $-$25\% & \textbf{\boldmath$-$19\%} & $-$62\% & \textbf{\boldmath$-$16\%} & \textbf{\boldmath$-$40\%} & $-$8\% & \textbf{\boldmath$-$63\%} & $-$15\% \\
RC1\_2\_7 & 3.18 & 69 & 1.43 & 1.37 & $-$23\% & $-$16\% & $-$66\% & \textbf{\boldmath$-$4\%} & \textbf{\boldmath$-$40\%} & \textbf{\boldmath$-$19\%} & \textbf{\boldmath$-$70\%} & $-$1\% \\
RC1\_2\_8 & 3.95 & 72 & 1.52 & 2.05 & \textbf{\boldmath$-$19\%} & \textbf{\boldmath$-$25\%} & \textbf{\boldmath$-$65\%} & \textbf{\boldmath+6\%} & $-$14\% & $-$19\% & $-$53\% & +22\% \\
RC1\_2\_9 & 4.53 & 71 & 1.75 & 2.34 & $-$13\% & \textbf{\boldmath$-$21\%} & $-$65\% & +21\% & \textbf{\boldmath$-$33\%} & \textbf{\boldmath$-$21\%} & \textbf{\boldmath$-$80\%} & \textbf{\boldmath+4\%} \\
RC1\_2\_10 & 5.95 & 84 & 1.95 & 3.75 & $-$8\% & $-$29\% & $-$76\% & +22\% & \textbf{\boldmath$-$40\%} & \textbf{\boldmath$-$51\%} & \textbf{\boldmath$-$88\%} & \textbf{\boldmath$-$13\%} \\
RC2\_2\_1 & 12.74 & 279 & 10.10 & 1.77 & $-$70\% & $-$63\% & \textbf{\boldmath$-$85\%} & \textbf{\boldmath$-$56\%} & \textbf{\boldmath$-$79\%} & \textbf{\boldmath$-$65\%} & \textbf{\boldmath$-$85\%} & $-$51\% \\
RC2\_2\_2 & 21.65 & 301 & 16.31 & 4.06 & \textbf{\boldmath$-$72\%} & \textbf{\boldmath$-$59\%} & \textbf{\boldmath$-$86\%} & \textbf{\boldmath$-$45\%} & $-$42\% & $-$27\% & $-$66\% & +56\% \\
RC2\_2\_3 & 151.55 & 517 & 109.01 & 39.15 & $-$82\% & $-$59\% & \textbf{\boldmath$-$94\%} & $-$55\% & \textbf{\boldmath$-$86\%} & \textbf{\boldmath$-$62\%} & \textbf{\boldmath$-$94\%} & \textbf{\boldmath$-$65\%} \\
RC2\_2\_4 & 983.54 & 1205 & 705.13 & 269.02 & $-$91\% & \textbf{\boldmath$-$80\%} & \textbf{\boldmath$-$98\%} & $-$76\% & \textbf{\boldmath$-$93\%} & $-$76\% & \textbf{\boldmath$-$98\%} & \textbf{\boldmath$-$80\%} \\
RC2\_2\_5 & 42.17 & 371 & 31.52 & 9.11 & \textbf{\boldmath$-$79\%} & \textbf{\boldmath$-$68\%} & \textbf{\boldmath$-$92\%} & \textbf{\boldmath$-$46\%} & $-$78\% & $-$60\% & $-$88\% & \textbf{\boldmath$-$46\%} \\
RC2\_2\_6 & 61.00 & 447 & 50.86 & 7.96 & \textbf{\boldmath$-$90\%} & \textbf{\boldmath$-$69\%} & \textbf{\boldmath$-$96\%} & \textbf{\boldmath$-$66\%} & $-$88\% & $-$62\% & $-$94\% & $-$55\% \\
RC2\_2\_7 & 86.81 & 441 & 71.90 & 12.56 & $-$86\% & \textbf{\boldmath$-$60\%} & \textbf{\boldmath$-$95\%} & $-$47\% & \textbf{\boldmath$-$90\%} & $-$59\% & \textbf{\boldmath$-$95\%} & \textbf{\boldmath$-$62\%} \\
RC2\_2\_8 & 221.56 & 643 & 175.31 & 42.20 & \textbf{\boldmath$-$90\%} & \textbf{\boldmath$-$75\%} & \textbf{\boldmath$-$97\%} & \textbf{\boldmath$-$64\%} & $-$89\% & $-$66\% & $-$96\% & $-$61\% \\
RC2\_2\_9 & 338.97 & 754 & 276.98 & 56.88 & $-$93\% & \textbf{\boldmath$-$83\%} & \textbf{\boldmath$-$99\%} & $-$71\% & \textbf{\boldmath$-$94\%} & $-$80\% & \textbf{\boldmath$-$99\%} & \textbf{\boldmath$-$72\%} \\
RC2\_2\_10 & 439.95 & 857 & 339.14 & 95.22 & $-$92\% & \textbf{\boldmath$-$79\%} & \textbf{\boldmath$-$98\%} & $-$70\% & \textbf{\boldmath$-$93\%} & $-$77\% & \textbf{\boldmath$-$98\%} & \textbf{\boldmath$-$73\%} \\
\midrule
Total & 3031.99 & 9080 & 2163.15 & 814.11 & $-$88\% & \textbf{\boldmath$-$66\%} & \textbf{\boldmath$-$97\%} & $-$67\% & \textbf{\boldmath$-$89\%} & $-$62\% & $-$96\% & \textbf{\boldmath$-$70\%} \\
Geo.\ mean & 11.67 & 138 & 5.62 & 4.00 & $-$61\% & \textbf{\boldmath$-$49\%} & \textbf{\boldmath$-$85\%} & $-$36\% & \textbf{\boldmath$-$66\%} & $-$45\% & $-$84\% & \textbf{\boldmath$-$38\%} \\
\midrule
Total, all & 14451.06 & 32812 & 11615.22 & 2643.65 & \textbf{\boldmath$-$94\%} & \textbf{\boldmath$-$73\%} & \textbf{\boldmath$-$98\%} & \textbf{\boldmath$-$78\%} & \textbf{\boldmath$-$94\%} & $-$69\% & \textbf{\boldmath$-$98\%} & $-$76\% \\
Geo.\ mean, all& 10.84 & 144 & 5.38 & 3.28 & $-$71\% & \textbf{\boldmath$-$56\%} & \textbf{\boldmath$-$89\%} & \textbf{\boldmath$-$52\%} & \textbf{\boldmath$-$74\%} & $-$53\% & $-$87\% & $-$50\% \\
\bottomrule
\end{tabular}}
\end{table}

\begin{table}[htb]
\centering
\caption{Per-instance comparison of the two fastest methods at $K=50$ on the AI/ANI, SSTriples and GI families of BPPLIB.}
\label{tab:csp-top2-per-instance}
\small
\setlength{\tabcolsep}{2pt}
\resizebox{\linewidth}{!}{%
\begin{tabular}{l rrrr rrrr rrrr}
\toprule
 & \multicolumn{4}{c}{Standard CG} & \multicolumn{8}{c}{Change vs.\ standard CG} \\
\cmidrule(lr){2-5} \cmidrule(lr){6-13}
 & & & & & \multicolumn{4}{c}{\texttt{SCDP}} & \multicolumn{4}{c}{\texttt{PDCGM}} \\
\cmidrule(lr){6-9} \cmidrule(lr){10-13}
Instance & CG (s) & Iter. & RMP (s) & PP (s) & CG & Iter. & RMP & PP & CG & Iter. & RMP & PP \\
\midrule
\multicolumn{13}{l}{\textbf{AI/ANI ($|\mathcal{I}| = 15$)}} \\
\quad 201\_2500\_DI\_31 & 0.62 & 78 & 0.46 & 0.11 & \textbf{+15\%} & \textbf{\textminus{}14\%} & \textbf{\textminus{}29\%} & \textbf{\textminus{}6\%} & +18\% & +5\% & \textminus{}11\% & +13\% \\
\quad 201\_2500\_DI\_44 & 0.64 & 78 & 0.51 & 0.09 & +20\% & \textbf{\textminus{}6\%} & +4\% & \textbf{\textminus{}2\%} & \textbf{+6\%} & \textminus{}4\% & \textbf{\textminus{}23\%} & +11\% \\
\quad 201\_2500\_NR\_0 & 0.49 & 72 & 0.36 & 0.09 & \textbf{+36\%} & \textbf{\textminus{}4\%} & +23\% & \textbf{+1\%} & +47\% & +12\% & \textbf{+19\%} & +32\% \\
\quad 201\_2500\_NR\_1 & 0.66 & 78 & 0.52 & 0.10 & \textbf{\textminus{}7\%} & \textbf{\textminus{}6\%} & \textbf{\textminus{}30\%} & \textbf{\textminus{}3\%} & +18\% & \textminus{}1\% & \textminus{}6\% & +15\% \\
\quad 201\_2500\_NR\_16 & 0.54 & 81 & 0.40 & 0.10 & \textbf{+12\%} & \textbf{\textminus{}11\%} & \textbf{+5\%} & \textbf{+3\%} & +45\% & +9\% & +22\% & +24\% \\
\quad 201\_2500\_NR\_38 & 0.66 & 82 & 0.50 & 0.11 & \textbf{+19\%} & \textbf{\textminus{}3\%} & \textbf{\textminus{}3\%} & \textbf{\textminus{}1\%} & +21\% & +4\% & \textminus{}2\% & +3\% \\
\quad 402\_10000\_DI\_6 & 2.30 & 138 & 1.79 & 0.40 & \textbf{\textminus{}6\%} & \textminus{}1\% & \textbf{\textminus{}12\%} & \textbf{+2\%} & +36\% & \textbf{\textminus{}5\%} & +31\% & +3\% \\
\quad 402\_10000\_DI\_40 & 5.03 & 157 & 4.32 & 0.57 & \textbf{\textminus{}42\%} & \textbf{\textminus{}11\%} & \textbf{\textminus{}47\%} & \textbf{\textminus{}2\%} & +8\% & +2\% & 0\% & +20\% \\
\quad 402\_10000\_NR\_11 & 3.22 & 140 & 2.59 & 0.51 & \textbf{\textminus{}36\%} & \textbf{\textminus{}8\%} & \textbf{\textminus{}42\%} & \textbf{\textminus{}5\%} & +27\% & +1\% & +22\% & +7\% \\
\quad 600\_20000\_DI\_24 & 8.11 & 198 & 6.36 & 1.53 & \textbf{\textminus{}24\%} & \textbf{\textminus{}10\%} & \textbf{\textminus{}24\%} & \textbf{\textminus{}9\%} & +18\% & \textminus{}4\% & +16\% & +2\% \\
\quad 600\_20000\_DI\_48 & 11.55 & 215 & 9.69 & 1.61 & \textbf{\textminus{}25\%} & +1\% & \textbf{\textminus{}31\%} & +5\% & \textminus{}22\% & \textbf{\textminus{}19\%} & \textminus{}28\% & \textbf{\textminus{}13\%} \\
\quad 600\_20000\_DI\_49 & 10.46 & 203 & 8.63 & 1.51 & \textbf{\textminus{}34\%} & +6\% & \textbf{\textminus{}37\%} & +3\% & \textminus{}10\% & \textbf{\textminus{}11\%} & \textminus{}16\% & \textbf{\textminus{}6\%} \\
\quad 600\_20000\_NR\_5 & 11.75 & 214 & 9.74 & 1.66 & \textbf{\textminus{}41\%} & +3\% & \textbf{\textminus{}44\%} & +6\% & \textminus{}19\% & \textbf{\textminus{}12\%} & \textminus{}23\% & \textbf{\textminus{}15\%} \\
\quad 600\_20000\_NR\_37 & 16.17 & 233 & 14.02 & 1.88 & \textbf{\textminus{}31\%} & \textminus{}9\% & \textminus{}34\% & \textbf{\textminus{}6\%} & \textminus{}28\% & \textbf{\textminus{}10\%} & \textbf{\textminus{}35\%} & +5\% \\
\quad 600\_20000\_NR\_48 & 13.75 & 220 & 11.74 & 1.68 & \textbf{\textminus{}39\%} & +1\% & \textbf{\textminus{}42\%} & \textbf{\textminus{}1\%} & \textminus{}8\% & \textbf{\textminus{}8\%} & \textminus{}17\% & +34\% \\
\cmidrule(lr){1-13}
\quad Total & 85.95 & 2187 & 71.64 & 11.95 & \textbf{\textminus{}33\%} & \textbf{\textminus{}7\%} & \textbf{\textminus{}39\%} & \textbf{\textminus{}2\%} & \textminus{}8\% & \textminus{}6\% & \textminus{}16\% & +3\% \\
\midrule
\multicolumn{13}{l}{\textbf{SSTriples ($|\mathcal{I}| = 15$))}} \\
\quad N216W10000-005 & 1.16 & 135 & 0.61 & 0.35 & \textbf{\textminus{}54\%} & \textbf{\textminus{}64\%} & \textbf{\textminus{}63\%} & \textbf{\textminus{}37\%} & +2\% & \textminus{}16\% & \textminus{}11\% & \textminus{}6\% \\
\quad N216W10000-010 & 0.91 & 124 & 0.53 & 0.30 & \textbf{\textminus{}57\%} & \textbf{\textminus{}72\%} & \textbf{\textminus{}70\%} & \textbf{\textminus{}43\%} & +14\% & \textminus{}24\% & \textminus{}24\% & \textminus{}12\% \\
\quad N216W10000-024 & 0.91 & 117 & 0.53 & 0.31 & \textbf{\textminus{}56\%} & \textbf{\textminus{}72\%} & \textbf{\textminus{}69\%} & \textbf{\textminus{}42\%} & +11\% & \textminus{}15\% & \textminus{}22\% & +1\% \\
\quad N216W10000-029 & 0.75 & 111 & 0.44 & 0.25 & \textbf{\textminus{}46\%} & \textbf{\textminus{}61\%} & \textbf{\textminus{}64\%} & \textbf{\textminus{}32\%} & +22\% & \textminus{}10\% & \textminus{}6\% & \textminus{}2\% \\
\quad N216W10000-040 & 0.94 & 124 & 0.55 & 0.31 & \textbf{\textminus{}51\%} & \textbf{\textminus{}57\%} & \textbf{\textminus{}69\%} & \textbf{\textminus{}33\%} & +10\% & \textminus{}19\% & \textminus{}17\% & \textminus{}8\% \\
\quad N216W10000-043 & 0.82 & 112 & 0.46 & 0.29 & \textbf{\textminus{}57\%} & \textbf{\textminus{}74\%} & \textbf{\textminus{}69\%} & \textbf{\textminus{}48\%} & +17\% & \textminus{}14\% & \textminus{}15\% & \textminus{}2\% \\
\quad N216W10000-047 & 0.98 & 125 & 0.57 & 0.33 & \textbf{\textminus{}48\%} & \textbf{\textminus{}74\%} & \textbf{\textminus{}71\%} & \textbf{\textminus{}50\%} & \textminus{}1\% & \textminus{}20\% & \textminus{}24\% & \textminus{}15\% \\
\quad N405W15000-003 & 6.15 & 292 & 4.16 & 1.72 & \textbf{\textminus{}68\%} & \textbf{\textminus{}72\%} & \textbf{\textminus{}77\%} & \textbf{\textminus{}44\%} & \textminus{}18\% & \textminus{}24\% & \textminus{}30\% & \textminus{}21\% \\
\quad N405W15000-009 & 4.90 & 251 & 2.94 & 1.61 & \textbf{\textminus{}61\%} & \textbf{\textminus{}65\%} & \textbf{\textminus{}70\%} & \textbf{\textminus{}46\%} & \textminus{}16\% & \textminus{}19\% & \textminus{}28\% & \textminus{}24\% \\
\quad N405W15000-010 & 5.80 & 275 & 3.69 & 1.81 & \textbf{\textminus{}65\%} & \textbf{\textminus{}64\%} & \textbf{\textminus{}75\%} & \textbf{\textminus{}47\%} & \textminus{}13\% & \textminus{}18\% & \textminus{}24\% & \textminus{}24\% \\
\quad N405W15000-015 & 5.76 & 283 & 3.69 & 1.79 & \textbf{\textminus{}65\%} & \textbf{\textminus{}69\%} & \textbf{\textminus{}75\%} & \textbf{\textminus{}47\%} & \textminus{}22\% & \textminus{}27\% & \textminus{}34\% & \textminus{}31\% \\
\quad N405W15000-016 & 5.96 & 299 & 3.67 & 1.89 & \textbf{\textminus{}69\%} & \textbf{\textminus{}71\%} & \textbf{\textminus{}76\%} & \textbf{\textminus{}54\%} & \textminus{}30\% & \textminus{}32\% & \textminus{}41\% & \textminus{}35\% \\
\quad N405W15000-018 & 5.64 & 281 & 3.49 & 1.76 & \textbf{\textminus{}67\%} & \textbf{\textminus{}72\%} & \textbf{\textminus{}75\%} & \textbf{\textminus{}52\%} & \textminus{}26\% & \textminus{}26\% & \textminus{}40\% & \textminus{}30\% \\
\quad N405W15000-024 & 7.79 & 341 & 5.23 & 2.12 & \textbf{\textminus{}70\%} & \textbf{\textminus{}68\%} & \textbf{\textminus{}81\%} & \textbf{\textminus{}45\%} & \textminus{}44\% & \textminus{}40\% & \textminus{}56\% & \textminus{}39\% \\
\quad N405W15000-030 & 5.13 & 267 & 3.29 & 1.59 & \textbf{\textminus{}62\%} & \textbf{\textminus{}65\%} & \textbf{\textminus{}73\%} & \textbf{\textminus{}42\%} & \textminus{}20\% & \textminus{}25\% & \textminus{}33\% & \textminus{}26\% \\
\cmidrule(lr){1-13}
\quad Total & 53.58 & 3137 & 33.83 & 16.42 & \textbf{\textminus{}65\%} & \textbf{\textminus{}68\%} & \textbf{\textminus{}75\%} & \textbf{\textminus{}46\%} & \textminus{}21\% & \textminus{}24\% & \textminus{}35\% & \textminus{}26\% \\
\midrule
\multicolumn{13}{l}{\textbf{GI ($|\mathcal{I}| = 15$)}} \\
\quad csAA125\_4 & 0.28 & 38 & 0.05 & 0.22 & \textbf{\textminus{}39\%} & \textbf{\textminus{}55\%} & \textbf{\textminus{}36\%} & \textbf{\textminus{}21\%} & +4\% & \textminus{}21\% & \textminus{}30\% & \textminus{}6\% \\
\quad csAA125\_5 & 0.30 & 39 & 0.04 & 0.23 & \textminus{}5\% & \textbf{\textminus{}56\%} & \textbf{\textminus{}43\%} & \textminus{}19\% & \textbf{\textminus{}14\%} & \textminus{}31\% & \textminus{}42\% & \textbf{\textminus{}26\%} \\
\quad csAA125\_17 & 0.30 & 41 & 0.06 & 0.23 & \textbf{\textminus{}47\%} & \textbf{\textminus{}61\%} & \textminus{}52\% & \textbf{\textminus{}31\%} & \textminus{}18\% & \textminus{}44\% & \textbf{\textminus{}56\%} & \textminus{}22\% \\
\quad csAA250\_11 & 1.04 & 93 & 0.34 & 0.64 & \textbf{\textminus{}54\%} & \textbf{\textminus{}67\%} & \textbf{\textminus{}62\%} & \textbf{\textminus{}41\%} & \textminus{}18\% & \textminus{}29\% & \textminus{}42\% & \textminus{}22\% \\
\quad csAA250\_18 & 1.07 & 97 & 0.34 & 0.65 & \textbf{\textminus{}56\%} & \textbf{\textminus{}67\%} & \textbf{\textminus{}64\%} & \textbf{\textminus{}44\%} & \textminus{}32\% & \textminus{}38\% & \textminus{}59\% & \textminus{}33\% \\
\quad csAA500\_7 & 5.34 & 246 & 3.01 & 2.07 & \textbf{\textminus{}68\%} & \textbf{\textminus{}75\%} & \textbf{\textminus{}75\%} & \textbf{\textminus{}54\%} & \textminus{}43\% & \textminus{}48\% & \textminus{}63\% & \textminus{}25\% \\
\quad csAA500\_13 & 5.24 & 260 & 2.95 & 2.04 & \textbf{\textminus{}68\%} & \textbf{\textminus{}75\%} & \textbf{\textminus{}76\%} & \textbf{\textminus{}56\%} & \textminus{}44\% & \textminus{}47\% & \textminus{}61\% & \textminus{}31\% \\
\quad csAA500\_15 & 5.93 & 261 & 3.44 & 2.23 & \textbf{\textminus{}68\%} & \textbf{\textminus{}75\%} & \textbf{\textminus{}75\%} & \textbf{\textminus{}55\%} & \textminus{}52\% & \textminus{}50\% & \textminus{}65\% & \textminus{}42\% \\
\quad csAB125\_7 & 0.36 & 40 & 0.08 & 0.25 & \textbf{\textminus{}16\%} & \textbf{\textminus{}32\%} & \textbf{\textminus{}28\%} & \textbf{+12\%} & +36\% & +18\% & \textminus{}2\% & +28\% \\
\quad csAB250\_5 & 1.23 & 83 & 0.55 & 0.61 & \textbf{\textminus{}8\%} & \textbf{\textminus{}30\%} & \textminus{}16\% & +11\% & \textminus{}6\% & \textminus{}8\% & \textbf{\textminus{}30\%} & \textbf{\textminus{}1\%} \\
\quad csAB500\_15 & 5.04 & 157 & 3.34 & 1.53 & \textbf{\textminus{}27\%} & \textbf{\textminus{}46\%} & \textminus{}34\% & \textbf{\textminus{}9\%} & \textminus{}15\% & \textminus{}16\% & \textbf{\textminus{}40\%} & +23\% \\
\quad csBA250\_6 & 1.44 & 117 & 0.48 & 0.78 & \textbf{\textminus{}66\%} & \textbf{\textminus{}71\%} & \textbf{\textminus{}75\%} & \textbf{\textminus{}50\%} & \textminus{}43\% & \textminus{}45\% & \textminus{}65\% & \textminus{}36\% \\
\quad csBA500\_8 & 5.24 & 272 & 3.04 & 1.97 & \textbf{\textminus{}70\%} & \textbf{\textminus{}76\%} & \textbf{\textminus{}79\%} & \textbf{\textminus{}58\%} & \textminus{}55\% & \textminus{}54\% & \textminus{}68\% & \textminus{}47\% \\
\quad csBB250\_8 & 1.03 & 77 & 0.48 & 0.50 & \textbf{\textminus{}23\%} & \textbf{\textminus{}42\%} & \textbf{\textminus{}32\%} & \textbf{\textminus{}1\%} & \textminus{}1\% & \textminus{}4\% & \textminus{}28\% & +4\% \\
\quad csBB500\_1 & 5.15 & 164 & 3.46 & 1.55 & \textbf{\textminus{}24\%} & \textbf{\textminus{}44\%} & \textminus{}32\% & \textbf{\textminus{}3\%} & \textminus{}20\% & \textminus{}19\% & \textbf{\textminus{}40\%} & +8\% \\
\cmidrule(lr){1-13}
\quad Total & 38.99 & 1985 & 21.65 & 15.49 & \textbf{\textminus{}52\%} & \textbf{\textminus{}64\%} & \textbf{\textminus{}59\%} & \textbf{\textminus{}38\%} & \textminus{}35\% & \textminus{}37\% & \textminus{}54\% & \textminus{}21\% \\
\bottomrule
\end{tabular}}
\end{table}

\clearpage
\subsection{\texorpdfstring{{Generality across pricing structures: GAP and GCP}}{Generality across pricing structures: GAP and GCP}}
\label{app:E_gen}

{To test whether the gains of \texttt{SCDP} depend on the structure of routing and cutting stock, we evaluate it on two further CG applications whose pricing problems differ from those of Section~\ref{sec:experiments}: the generalized assignment problem (GAP), whose pricing problem is the 0-1 knapsack problem, and the graph coloring problem (GCP), whose pricing problem is the maximum weight independent set problem.}

\paragraph{{Instances.}} {For GAP, training instances are generated with the same generators as the public benchmark \citep{chu1997genetic,laguna1995tabu}, and testing uses types C, D, and E with up to 1000 jobs from the OR-Library sets gapc and gapd \citep{chu1997genetic} and from \citet{yagiura2004ejection}. Types A and B are not used because they are trivial. For GCP, we follow the setup of \texttt{ASCG} \citep{shen2024adaptive}: training uses the 100-vertex graphs of MATILDA \citep{smithmiles2014towards}, and testing uses Trick's COLOR instances (\url{https://mat.tepper.cmu.edu/COLOR/instances.html}). On both benchmarks, we test on the instances that standard CG solves within one hour, giving 23 GAP and 19 GCP instances.}

\paragraph{{Solvers.}} {For both problems, the RMP is solved with Gurobi~12.0.2 \citep{gurobi}. GAP pricing is solved exactly by a dynamic programming algorithm for the 0-1 knapsack problem, and GCP pricing exactly by a branch-and-bound algorithm for the maximum weight independent set problem, both implemented in C. Each pricing call adds at most $K=50$ columns for GAP and $K=1$ for GCP, and all methods share the same pricer and column cap within each comparison. \texttt{IPS} is not included because it is slower than standard CG on both benchmarks.}

\begin{figure}[htb]
    \centering
    \begin{minipage}{0.48\linewidth}
        \centering
        \includegraphics[width=\linewidth]{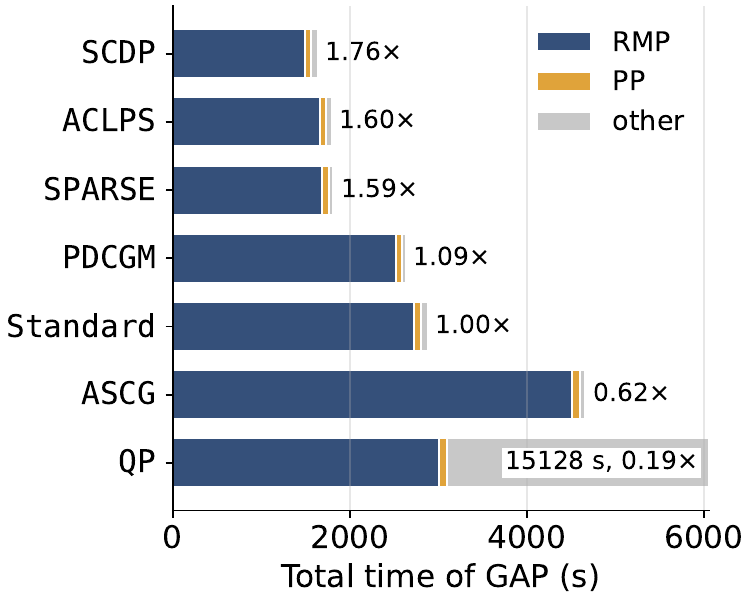}\\
        {\small (a) GAP}
    \end{minipage}\hfill
    \begin{minipage}{0.48\linewidth}
        \centering
        \includegraphics[width=\linewidth]{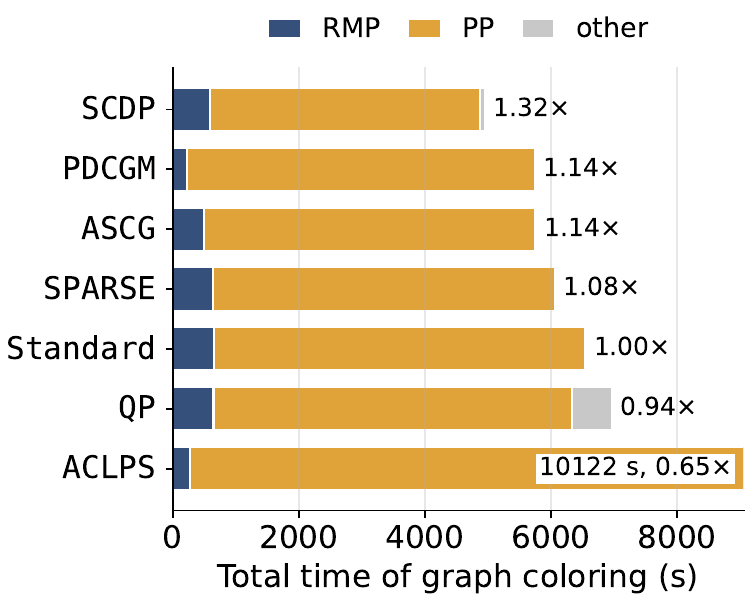}\\
        {\small (b) GCP}
    \end{minipage}
    \caption{{Total CG time on (a) GAP at $K=50$ and (b) GCP at $K=1$, split into RMP, PP, and other time, with speedups over standard CG next to each bar.}}
    \label{fig:time-split-gap-gcp}
\end{figure}

\paragraph{{Results.}} {Figure~\ref{fig:time-split-gap-gcp} summarizes the results, and Tables~\ref{tab:pdcgm-vs-scdp-per-instance-gap} and \ref{tab:top2-per-instance-gcp} report per-instance results. \texttt{SCDP} attains the lowest total CG time and the fewest total RMP iterations on both benchmarks. It reduces total CG time relative to standard CG by 43\% on GAP ($1.76\times$) and 24\% on GCP ($1.32\times$), ahead of the strongest baselines \texttt{ACLPS} ($1.60\times$) and \texttt{PDCGM} ($1.14\times$), respectively. Notably, \texttt{SCDP} exhibits a longer runtime than standard CG on certain GCP instances. This occurs because, to maintain an identical experimental setup to \texttt{ASCG}, we restricted column generation to a single column per iteration. Doing so substantially increases the likelihood of reverting to the RMP dual, thereby inflating the overall runtime. This issue that can be naturally mitigated by adding multiple columns simultaneously.}

\begin{table}[t]
\centering
\caption{{Per-instance comparison of the two fastest methods at $K=50$ on the GAP benchmark.}}
\label{tab:pdcgm-vs-scdp-per-instance-gap}
\small
\setlength{\tabcolsep}{2pt}
\resizebox{\linewidth}{!}{%
\begin{tabular}{l rrrr rrrr rrrr}
\toprule
 & \multicolumn{4}{c}{Standard CG} & \multicolumn{8}{c}{Change vs.\ standard CG} \\
\cmidrule(lr){2-5} \cmidrule(lr){6-13}
 & & & & & \multicolumn{4}{c}{\texttt{SCDP}} & \multicolumn{4}{c}{\texttt{ACLPS}} \\
\cmidrule(lr){6-9} \cmidrule(lr){10-13}
Instance & CG (s) & Iter. & RMP (s) & PP (s) & CG & Iter. & RMP & PP & CG & Iter. & RMP & PP \\
\midrule
c05100 & 6.03 & 300 & 4.94 & 0.38 & $-$9\% & $-$36\% & $-$1\% & $-$38\% & $-$46\% & $-$40\% & $-$71\% & $-$50\% \\
c05200 & 483.65 & 2685 & 464.94 & 4.87 & $-$38\% & $-$64\% & $-$37\% & $-$22\% & $-$57\% & $-$58\% & $-$65\% & $+$13\% \\
c10100 & 1.39 & 137 & 1.00 & 0.18 & $-$21\% & $-$23\% & $-$17\% & $-$34\% & $-$12\% & $-$37\% & $-$64\% & $-$36\% \\
c10200 & 45.62 & 655 & 43.19 & 1.08 & $-$43\% & $-$36\% & $-$42\% & $-$50\% & $-$56\% & $-$51\% & $-$68\% & $-$39\% \\
c20100 & 0.39 & 65 & 0.24 & 0.07 & $+$10\% & 0\% & $-$11\% & $+$66\% & $+$74\% & $-$6\% & $-$21\% & $+$48\% \\
c20200 & 8.71 & 321 & 7.72 & 0.51 & $-$37\% & $-$28\% & $-$36\% & $-$43\% & $-$33\% & $-$44\% & $-$58\% & $-$26\% \\
c20400 & 446.01 & 1758 & 432.82 & 8.56 & $-$44\% & $-$47\% & $-$46\% & $+$51\% & $-$68\% & $-$46\% & $-$74\% & $-$16\% \\
c40400 & 80.39 & 701 & 77.54 & 1.51 & $-$37\% & $-$32\% & $-$38\% & $-$10\% & $-$53\% & $-$33\% & $-$61\% & $-$33\% \\
d05100 & 5.46 & 271 & 4.22 & 0.72 & $-$30\% & $-$32\% & $-$23\% & $-$58\% & $+$23\% & $+$3\% & $-$24\% & $+$24\% \\
d05200 & 323.72 & 1734 & 292.77 & 24.52 & $-$20\% & $-$57\% & $-$17\% & $-$38\% & $-$11\% & $-$8\% & $-$30\% & $-$34\% \\
d10100 & 1.55 & 110 & 1.10 & 0.25 & $+$17\% & $-$10\% & $+$30\% & $-$16\% & $+$1\% & $-$21\% & $-$46\% & $-$11\% \\
d10200 & 31.49 & 581 & 26.82 & 3.70 & $-$13\% & $-$30\% & $-$12\% & $-$12\% & $-$27\% & $-$17\% & $-$52\% & $-$8\% \\
d20100 & 0.76 & 72 & 0.47 & 0.17 & $+$23\% & 0\% & $+$15\% & $+$64\% & $+$8\% & $-$11\% & $-$38\% & $+$1\% \\
d20200 & 13.18 & 265 & 11.55 & 1.06 & $-$5\% & $-$14\% & $-$3\% & $-$17\% & $-$29\% & $-$16\% & $-$53\% & $+$11\% \\
d20400 & 406.52 & 1263 & 392.42 & 10.88 & $-$23\% & $-$35\% & $-$24\% & $+$9\% & $-$42\% & $-$15\% & $-$51\% & $+$22\% \\
d40400 & 102.31 & 637 & 97.98 & 3.23 & $-$37\% & $-$14\% & $-$38\% & $-$13\% & $-$55\% & $-$29\% & $-$62\% & $-$15\% \\
e05100 & 4.28 & 314 & 3.56 & 0.28 & $+$14\% & $-$30\% & $+$24\% & $-$32\% & $+$3\% & $-$22\% & $-$46\% & $-$20\% \\
e05200 & 725.38 & 3472 & 691.44 & 3.42 & $-$77\% & $-$66\% & $-$77\% & $-$65\% & $-$10\% & $-$12\% & $-$24\% & $-$18\% \\
e10100 & 1.17 & 147 & 0.92 & 0.12 & $+$21\% & $-$13\% & $+$31\% & $-$11\% & $+$5\% & $-$13\% & $-$40\% & $+$10\% \\
e10200 & 42.69 & 938 & 39.83 & 1.36 & $-$22\% & $-$43\% & $-$21\% & $-$39\% & $-$35\% & $-$34\% & $-$53\% & $-$30\% \\
e20100 & 1.30 & 105 & 0.88 & 0.23 & $+$34\% & $+$1\% & $+$51\% & $-$3\% & $+$61\% & $+$12\% & $+$1\% & $+$17\% \\
e20200 & 12.08 & 406 & 10.82 & 0.72 & $+$1\% & $-$27\% & $+$4\% & $-$24\% & $-$35\% & $-$32\% & $-$55\% & $-$19\% \\
e40400 & 134.08 & 928 & 117.56 & 14.97 & $-$30\% & $-$24\% & $-$33\% & $-$4\% & $-$50\% & $-$38\% & $-$63\% & $-$8\% \\
\midrule
Total & 2878.14 & 17865 & 2724.73 & 82.81 & \textbf{\boldmath$-$43\%} & \textbf{\boldmath$-$46\%} & $-$43\% & \textbf{\boldmath$-$14\%} & $-$38\% & $-$29\% & \textbf{\boldmath$-$50\%} & $-$13\% \\
Geo.\ mean & 19.01 & 436 & 15.98 & 1.08 & $-$21\% & \textbf{\boldmath$-$31\%} & $-$20\% & \textbf{\boldmath$-$21\%} & \textbf{\boldmath$-$27\%} & $-$27\% & \textbf{\boldmath$-$52\%} & $-$12\% \\
\bottomrule
\end{tabular}}
\end{table}

\begin{table}[htb]
\centering
\caption{{Per-instance comparison of the two fastest methods at $K=1$ on the GCP benchmark.}}
\label{tab:top2-per-instance-gcp}
\small
\setlength{\tabcolsep}{2pt}
\resizebox{\linewidth}{!}{%
\begin{tabular}{l rrrr rrrr rrrr}
\toprule
 & \multicolumn{4}{c}{Standard CG} & \multicolumn{8}{c}{Change vs.\ standard CG} \\
\cmidrule(lr){2-5} \cmidrule(lr){6-13}
 & & & & & \multicolumn{4}{c}{\texttt{SCDP}} & \multicolumn{4}{c}{\texttt{PDCGM}} \\
\cmidrule(lr){6-9} \cmidrule(lr){10-13}
Instance & CG (s) & Iter. & RMP (s) & PP (s) & CG & Iter. & RMP & PP & CG & Iter. & RMP & PP \\
\midrule
DSJC1000.9 & 124.34 & 2485 & 108.33 & 14.84 & $+$136\% & $-$23\% & $+$133\% & $+$33\% & $-$29\% & $-$19\% & $-$32\% & $-$8\% \\
DSJC125.1 & 528.33 & 805 & 2.37 & 525.81 & $+$7\% & $-$42\% & $-$17\% & $+$7\% & $-$26\% & $-$42\% & $-$55\% & $-$26\% \\
DSJC250.5 & 23.74 & 926 & 6.68 & 16.89 & $+$14\% & $-$32\% & $+$29\% & $-$10\% & $-$13\% & $-$24\% & $-$53\% & $+$3\% \\
DSJC500.5 & 1876.79 & 2106 & 129.03 & 1747.08 & $-$14\% & $-$38\% & $-$27\% & $-$14\% & $-$2\% & $-$27\% & $-$79\% & $+$4\% \\
flat300\_20\_0 & 462.61 & 5552 & 44.39 & 416.48 & $-$99\% & $-$97\% & $-$97\% & $-$99.6\% & $-$15\% & $-$13\% & $-$2\% & $-$17\% \\
flat300\_26\_0 & 381.84 & 3986 & 59.41 & 321.14 & $-$94\% & $-$91\% & $-$91\% & $-$95\% & $-$2\% & $-$2\% & $-$43\% & $+$5\% \\
flat300\_28\_0 & 113.42 & 1182 & 22.88 & 90.17 & $-$8\% & $-$29\% & $-$1\% & $-$16\% & $-$16\% & $-$26\% & $-$70\% & $-$3\% \\
latin\_square\_10 & 36.39 & 625 & 34.52 & 1.54 & $+$102\% & 0\% & $+$91\% & $+$137\% & $-$38\% & $+$11\% & $-$57\% & $+$376\% \\
le450\_15a & 294.16 & 777 & 49.08 & 244.83 & $-$29\% & $-$46\% & $-$49\% & $-$27\% & $-$22\% & $-$49\% & $-$92\% & $-$8\% \\
le450\_15b & 252.55 & 716 & 46.10 & 206.22 & $-$36\% & $-$47\% & $-$56\% & $-$34\% & $-$22\% & $-$47\% & $-$92\% & $-$6\% \\
le450\_25b & 11.36 & 142 & 0.52 & 10.78 & $+$122\% & $-$15\% & $+$21\% & $+$124\% & $+$277\% & $+$61\% & $+$98\% & $+$287\% \\
le450\_25c & 774.43 & 928 & 56.64 & 717.49 & $-$30\% & $-$40\% & $-$29\% & $-$31\% & $-$28\% & $-$46\% & $-$90\% & $-$24\% \\
le450\_25d & 712.90 & 932 & 55.81 & 656.78 & $-$30\% & $-$44\% & $-$38\% & $-$30\% & $-$20\% & $-$46\% & $-$90\% & $-$14\% \\
myciel7 & 103.34 & 291 & 0.43 & 102.87 & $+$130\% & $-$25\% & $+$89\% & $+$129\% & $+$210\% & $-$26\% & $+$16\% & $+$211\% \\
queen12\_12 & 53.28 & 438 & 1.43 & 51.80 & $-$50\% & $-$53\% & $-$49\% & $-$51\% & $-$26\% & $-$39\% & $-$76\% & $-$25\% \\
queen13\_13 & 97.38 & 480 & 2.43 & 94.89 & $-$37\% & $-$51\% & $-$50\% & $-$37\% & $-$23\% & $-$44\% & $-$82\% & $-$22\% \\
queen14\_14 & 156.68 & 563 & 4.36 & 152.22 & $-$30\% & $-$43\% & $-$34\% & $-$31\% & $-$23\% & $-$45\% & $-$81\% & $-$21\% \\
queen15\_15 & 227.11 & 660 & 9.55 & 217.43 & $-$36\% & $-$47\% & $-$57\% & $-$36\% & $-$34\% & $-$48\% & $-$89\% & $-$31\% \\
queen16\_16 & 314.90 & 727 & 17.80 & 296.92 & $-$28\% & $-$43\% & $-$55\% & $-$27\% & $-$29\% & $-$49\% & $-$92\% & $-$26\% \\
\midrule
Total & 6545.52 & 24321 & 651.77 & 5886.20 & \textbf{\boldmath$-$24\%} & \textbf{\boldmath$-$59\%} & $-$9\% & \textbf{\boldmath$-$27\%} & $-$12\% & $-$23\% & \textbf{\boldmath$-$65\%} & $-$6\% \\
Geo.\ mean & 178.39 & 871 & 13.18 & 123.43 & \textbf{\boldmath$-$35\%} & \textbf{\boldmath$-$52\%} & $-$40\% & \textbf{\boldmath$-$40\%} & $-$9\% & $-$31\% & \textbf{\boldmath$-$72\%} & $+$9\% \\
\bottomrule
\end{tabular}}
\end{table}

\clearpage
\subsection{\texorpdfstring{{Generalization of the pretrained model to new instances}}{Generalization of the pretrained model to new instances}}
\label{app:E_ood}

{This subsection examines how different a test instance can be from the training instances for a trained \texttt{SCDP} model to remain useful.}

\paragraph{{Instances outside the training range.}} {We first measure how far the CVRP and CVRPTW test instances lie from the training instances with two core metrics of these problems \citep{solomon1987algorithms,desrochers1992new}: the capacity $Q/\bar d$ in units of mean customer demand, which is roughly the number of customers one vehicle can serve, and the time-window tightness $1-\frac{1}{n}\sum_i (l_i-e_i)/H$, where $e_i$ and $l_i$ are the earliest and latest visiting times of customer $i$ and $H$ is the due date of the depot. For each metric, we divide the test instances into three classes using the training instances: Class~I at or below the training median, Class~II between the training median and maximum, and Class~III above the training maximum, that is, outside the training range.}

{Tables~\ref{tab:cvrp-ood} and \ref{tab:cvrptw-ood} show that the test instances differ substantially from the training instances: 10 of the 20 CVRP test instances and 54 of the 116 CVRPTW test instances lie in Class~III of at least one metric. On CVRP, \texttt{SCDP} performs consistently across all classes, with both CG time and RMP iterations between 0.35 and 0.45 of standard CG. On CVRPTW, \texttt{SCDP} remains relatively stable as the time-window tightness varies, and its savings grow with capacity, primarily because the runtime of standard CG increases sharply with capacity. Instances outside the training range show no significant decline in performance.}

{We attribute this robustness to two properties of \texttt{SCDP}. First, the network reads the RMP as a bipartite graph rather than an instance parameter vector (Appendix~\ref{app:training-setup}). Its features are normalized, and message passing does not depend on the number of rows or columns, so the model focuses on the combinatorial pattern of the RMP, such as which rows are exactly covered and which columns have negative reduced cost at the anchor price. As a result, the representation generalizes naturally across instances of varying sizes and parameter scales. Second, \texttt{SCDP} is not a ``terminal dual'' one-shot prediction. It is embedded in every CG iteration and interacts with the RMP and the exact pricing subproblem. Even if a distribution shift biases the prediction at some iterations, the network predicts again from the updated RMP at the next iteration, so it may still predict accurately as CG converges, and CG correctness is unaffected, because termination is certified only by exact pricing at $y_t$.}

\begin{table}[htb]
\caption{{CVRP training and test instances and CG performance by capacity class. $Q/\bar d$ is the capacity in units of mean customer demand, with classes defined by the training median ($5.00$) and maximum ($8.01$). Entries are mean\,$\pm$\,standard deviation, and \texttt{SCDP} is reported as the per-instance ratio to standard CG.}}
\label{tab:cvrp-ood}
\begin{center}\footnotesize
\setlength{\tabcolsep}{3pt}
\begin{tabular}{@{}lrrrrrrr@{}}
\toprule
Set & Inst. & $n$ & $Q/\bar d$ & range & I ($\le 5.00$) & II ($5.00$--$8.01$) & III ($>8.01$) \\
\midrule
Train (XML) & 252 & 35 & 5.17{\scriptsize$\,\pm\,$1.38} & 3.00--8.01 & 130 & 122 & 0 \\
Test (X set) & 20 & 100--200 & 9.29{\scriptsize$\,\pm\,$5.22} & 3.24--21.00 & 5 & 5 & 10 \\
\midrule\midrule
\multicolumn{2}{@{}l}{Method (test set)} & \multicolumn{2}{c}{I: $Q/\bar d\le5.0$ (5)} & \multicolumn{2}{c}{II: $5.0$--$8.0$ (5)} & \multicolumn{2}{c}{III: $>8.0$ (10)} \\
\cmidrule(lr){3-4}\cmidrule(lr){5-6}\cmidrule(lr){7-8}
\multicolumn{2}{@{}l}{} & RMP iter. & CG time & RMP iter. & CG time & RMP iter. & CG time \\
\midrule
\multicolumn{2}{@{}l}{Standard CG (abs.)} & 36{\scriptsize$\,\pm\,$11} & 3.9{\scriptsize$\,\pm\,$2.6} s & 107{\scriptsize$\,\pm\,$59} & 28.1{\scriptsize$\,\pm\,$24.7} s & 162{\scriptsize$\,\pm\,$124} & 90.3{\scriptsize$\,\pm\,$82.2} s \\
\multicolumn{2}{@{}l}{\texttt{SCDP}} & 0.45{\scriptsize$\,\pm\,$0.08} & 0.45{\scriptsize$\,\pm\,$0.09} & 0.35{\scriptsize$\,\pm\,$0.15} & 0.39{\scriptsize$\,\pm\,$0.14} & 0.37{\scriptsize$\,\pm\,$0.18} & 0.43{\scriptsize$\,\pm\,$0.22} \\
\bottomrule
\end{tabular}
\end{center}
\end{table}

\begin{table}[htb]
\caption{{CVRPTW test instances and CG performance of \texttt{SCDP} by capacity and time-window tightness class, with class boundaries given by the training median and maximum of each metric. (a) Number of test instances. (b) and (c) Mean\,$\pm$\,standard deviation of the per-instance ratio to standard CG.}}
\label{tab:cvrptw-ood}
\begin{center}\footnotesize
\setlength{\tabcolsep}{4pt}
\begin{tabular}{@{}lccc@{}}
\toprule
Capacity class & \multicolumn{3}{c}{Time-window tightness class} \\
\cmidrule(l){2-4}
 & I ($\le0.55$) & II ($0.55$--$0.89$) & III ($>0.89$) \\
\midrule
\multicolumn{4}{@{}l}{(a) Instances} \\
I ($\le10.9$) & 4 & 3 & 3 \\
II ($10.9$--$48.6$) & 16 & 39 & 12 \\
III ($>48.6$) & 14 & 21 & 4 \\
\midrule
\multicolumn{4}{@{}l}{(b) CG time ratio to standard CG} \\
I ($\le10.9$) & 0.80{\scriptsize$\,\pm\,$0.10} & 0.74{\scriptsize$\,\pm\,$0.33} & 1.01{\scriptsize$\,\pm\,$0.22} \\
II ($10.9$--$48.6$) & 0.65{\scriptsize$\,\pm\,$0.38} & 0.64{\scriptsize$\,\pm\,$0.45} & 0.55{\scriptsize$\,\pm\,$0.46} \\
III ($>48.6$) & 0.16{\scriptsize$\,\pm\,$0.10} & 0.21{\scriptsize$\,\pm\,$0.10} & 0.15{\scriptsize$\,\pm\,$0.10} \\
\midrule
\multicolumn{4}{@{}l}{(c) RMP iteration ratio to standard CG} \\
I ($\le10.9$) & 0.75{\scriptsize$\,\pm\,$0.02} & 0.64{\scriptsize$\,\pm\,$0.08} & 0.99{\scriptsize$\,\pm\,$0.24} \\
II ($10.9$--$48.6$) & 0.64{\scriptsize$\,\pm\,$0.31} & 0.64{\scriptsize$\,\pm\,$0.36} & 0.53{\scriptsize$\,\pm\,$0.30} \\
III ($>48.6$) & 0.28{\scriptsize$\,\pm\,$0.13} & 0.39{\scriptsize$\,\pm\,$0.11} & 0.31{\scriptsize$\,\pm\,$0.04} \\
\bottomrule
\end{tabular}
\end{center}
\end{table}

\end{document}